\documentclass[11pt,a4paper]{article}
\usepackage[margin=26mm,headheight=14pt]{geometry}
\usepackage{lmodern,amsmath,amssymb,amsthm}
\usepackage[hidelinks,hypertexnames=false]{hyperref}
\hypersetup{pdftitle={A Better Bounding Function for Odd-Hole-Free Graphs}}
\newtheorem{theorem}{Theorem}[section]

\newtheorem{lemma}[theorem]{Lemma}
\newtheorem{claim}{Claim}[section]
\newtheorem{observation}{Observation}[section]

\numberwithin{equation}{section}
\newcommand{\sm}{\setminus}
\newcommand{\subs}{\subseteq}

\newcommand{\ch}{\chi}
\newcommand{\cl}{\omega}
\newcommand{\lev}{(L_0,\ldots,L_d)}

\allowdisplaybreaks[2]
\usepackage{needspace,etoolbox}
\BeforeBeginEnvironment{claim}{\Needspace{5\baselineskip}}
\BeforeBeginEnvironment{lemma}{\Needspace{5\baselineskip}}\BeforeBeginEnvironment{observation}{\Needspace{6\baselineskip}}
\title{An improved bounding function for odd-hole-free graphs}
\author{Ran Chen$^{1,}$\footnote{Email: nnuchen@foxmail.com.},  Qiming Hu$^{1,}$\footnote{Email:865550832@qq.com.},  \; Di Wu$^{2,}$\footnote{Email: diwu@njit.edu.cn. Supported by NSFC 12601670.}, \; Baogang  Xu$^{1,}$\footnote{Email: baogxu@njnu.edu.cn OR baogxu@hotmail.com. Supported by 2024YFA1013902.}\\\\
	\small $^1$Institute of Mathematics, School of Mathematical Sciences\\
	\small Nanjing Normal University, 1 Wenyuan Road,  Nanjing, 210023,  China\\
	\small $^2$Department of Mathematics and Physics\\
	\small Nanjing Institute of Technology, Nanjing 211167, China
}
\date{\vspace{-1em}}
\begin{document}
\maketitle
\begin{abstract}
A hole is an induced cycle of length at least four. A graph is odd-hole-free if it has no hole of odd length. For a graph $G$, let $\chi(G)$ and $\omega(G)$ denote its chromatic number and clique number, respectively. In this paper, we prove that every odd-hole-free graph $G$  satisfies $\chi(G)\leq 2^{4\omega(G)(\log_2\omega(G))^2}$. This improves the doubly exponential bound of Scott and Seymour. We also prove the following result. Let $A$ and $B$ be disjoint vertex sets in an odd-hole-free graph $G$, and let $k=\omega(A)\geq1$. Suppose that each vertex of $B$ has a neighbor in $A$ and that every induced path with nonadjacent ends in $A$ and all internal vertices in $B$ has even length. Then $B$ can be partitioned into at most $k^{2\log_2 k+2}$ sets such that every nonempty clique in each set has a common neighbor in $A$.

\begin{flushleft}

\end{flushleft}
\end{abstract}

\section{Introduction}
All graphs considered in this paper are finite and simple.
Let $V(G)$ and $E(G)$ denote  the vertex set and edge set of a graph $G$, respectively. The complement of $G$ is denoted by $\overline G$.
A \emph{clique} in $G$ is a set of pairwise adjacent
vertices, and a \emph{stable set} is a set of pairwise nonadjacent vertices.
A clique of size $k$ is called a \emph{$k$-clique}.
The \emph{clique number} $\cl(G)$ is the maximum size of a clique in $G$,
and the \emph{chromatic number} $\ch(G)$ is the minimum number of colors
required to color the vertices of $G$ so that adjacent vertices receive
different colors. For $X\subseteq V(G)$, let $G[X]$ denote the subgraph
of $G$ induced by $X$, and write $\ch(X)=\ch(G[X])$ and
$\cl(X)=\cl(G[X])$.

For distinct vertices $x,y$ of a graph $G$, we write $x\sim y$ if
they are adjacent and $x\not\sim y$ otherwise.
Let $X,Y$ be disjoint subsets of $V(G)$. We say that $X$ is
\emph{complete} to $Y$ if $x\sim y$ for all $x\in X$ and $y\in Y$,
and \emph{anticomplete} to $Y$ if $x\not\sim y$ for all $x\in X$ and
$y\in Y$. If $X=\{x\}$ we also say that $x$ is complete or
anticomplete to $Y$, respectively. The sets $X$ and $Y$ are \emph{pure} to each other if they are complete or anticomplete to each other. A vertex outside $Y$ is \emph{pure} to $Y$ if it is complete or anticomplete to $Y$. A \emph{common neighbor} of a set of vertices is a vertex adjacent to every vertex of the set. We say that $X$ \emph{covers} $Y$ if each vertex of $Y$
has a neighbor in $X$. Let $N_G(x)$ denote the set of neighbors of
$x$ in $G$. We often write $N(x)$ for $N_G(x)$. For arbitrary $X,Y\subs V(G)$, let $N_Y(x)=Y\cap N_G(x)$ and
$N_Y(X)=\bigcup_{x\in X}N_Y(x)$. We say that two sets $S,T$ \emph{meet} if $S\cap T\ne\emptyset$. A path meets a set if its vertex set meets that set. Two sets are
\emph{incomparable} if neither is a subset of the other. We sometimes
identify a component with its vertex set.

We use $P_t$ and $C_t$ to denote the path and the cycle on $t$ vertices,
respectively. For a family $\mathcal H$ of graphs, we say that $G$ is $\mathcal H$-free if no induced subgraph of $G$ is isomorphic to a member of $\mathcal H$. We write $H$-free for $\{H\}$-free and $(H_1,H_2)$-free for $\{H_1,H_2\}$-free.

The length of a path or a cycle is its number of edges.
An $xy$-path is a path with ends $x$ and $y$. For vertices $x,y$ in the same component of $G$, the \emph{distance} $d_G(x,y)$ is the length of a shortest $xy$-path in $G$. We write $d(x,y)$ when the graph is clear.
We call a path or cycle even or odd according to the parity of its length.
The \emph{interior} of a path is the set of its vertices other than
its ends. A path \emph{through} a set $S$ has all its internal vertices in $S$.

A \emph{hole} is an induced cycle of length at least four. An \emph{odd hole} is a hole of odd length, and an \emph{even hole} is a hole of even length. An \emph{antihole}
is the complement of a hole. An \emph{odd antihole} is the complement of an odd hole.

Following Scott and Seymour~\cite{SS}, we call a sequence
$\lev$ of pairwise disjoint nonempty subsets of $V(G)$ a \emph{levelling}
if $|L_0|=1$ and, for $1\leq i\leq d$, $L_{i-1}$ covers $L_i$ and
$L_i$ is anticomplete to $\bigcup_{j=0}^{i-2}L_j$. We call $L_i$ the $i$th \emph{level} for $0\le i\le d$. The \emph{depth} of $\lev$ is $d$. A neighbor in
$L_{i-1}$ of a vertex $x\in L_i$ is called a \emph{parent} of $x$.
We say that the \emph{parent rule} holds at $L_i$ if any two
adjacent vertices of $L_i$ have the same set of parents. In particular, the parent rule holds at $L_0$ since $\lvert L_0\rvert=1$.
For distinct nonadjacent $u,v\in L_i$, we call an induced $uv$ path a \emph{ceiling-$uv$-path} if its interior lies in $\bigcup_{j<i}L_j$, and a \emph{floor-$uv$-path} if its interior lies in $\bigcup_{j>i}L_j$. We do not require a ceiling path to meet $L_0$.

Clearly, $\chi(G)\geq\omega(G)$ for every graph $G$. In general, no function of $\omega(G)$ bounds $\chi(G)$. A family $\mathcal G$ of graphs is \emph{$\chi$-bounded} if there is a function $f$ such that $\chi(G)\leq f(\omega(G))$ for every induced subgraph $G$ of a graph of $\mathcal G$. Such a function $f$ is called a \emph{binding function} for $\mathcal G$. If $f$ can be chosen to be a polynomial, then $\mathcal G$ is \emph{polynomially $\chi$-bounded}. The study of binding functions goes back to Gy\'arf\'as~\cite{Gy75,Gyarfas}. We refer the reader to Scott and Seymour~\cite{SS-survey} for a survey. A graph $G$ is \emph{perfect} if $\chi(H)=\omega(H)$ for every induced subgraph $H$ of $G$. By the Strong Perfect Graph Theorem~\cite{SPGT}, a graph is perfect if and only if it has no odd hole and no odd antihole. In particular, every graph with no hole is perfect, since every odd antihole of length at least seven contains a hole of length four. What can we say about $\chi(G)$ if we forbid only the holes of one parity?

For even-hole-free graphs, Chudnovsky and Seymour~\cite{Even} proved that every such graph with at least one vertex has a vertex whose neighborhood is the union of two cliques. Each of these cliques has size at most $\omega(G)-1$. So every even-hole-free graph $G$ satisfies $\chi(G)\leq 2\omega(G)-1$.

For odd-hole-free graphs, even the existence of a binding function was open for many years. Gy\'arf\'as~\cite[Conjecture~3.4]{Gyarfas} conjectured that the class of odd-hole-free graphs is $\chi$-bounded. If $\omega(G)\leq2$ and $G$ has no odd hole, then $G$ is bipartite. The first case in which $\chi(G)$ more than $\omega(G)$ is $\omega(G)=3$. Chudnovsky, Robertson, Seymour and Thomas proved the following sharp bound.

\begin{lemma}[Chudnovsky, Robertson, Seymour and Thomas~\cite{CRST}]\label{T-1}
Every odd-hole-free graph of clique number at most three is four-colorable.
\end{lemma}

To see that the bound is sharp, let $G=\overline{C_7}$. Then $\omega(G)=3$ and $\chi(G)=4$.  Scott and Seymour~\cite{SS} proved the conjecture of Gy\'arf\'as in 2016. Chudnovsky, Scott, Seymour and Spirkl~\cite{Long} later proved that for every fixed integer $\ell\geq5$, the class of graphs with no odd hole of length at least $\ell$ is $\chi$-bounded. This result allows odd holes of length less than $\ell$. A different question is how small a binding function we can obtain if we forbid all odd holes.

Scott and Seymour~\cite[12.13]{SS-survey} considered graphs in which every hole has length four. They called these graphs \emph{short-holed} and obtained the bound $\chi(G)\leq 10^{20}2^{\omega(G)^2}$. They asked whether the class of short-holed graphs admits an exponential \(\chi\)-bounding function; they also asked whether $\chi(G)\leq\omega(G)^2$ holds for all short-holed graphs, or even for all odd-hole-free graphs.

One subclass of short-holed graphs has also been studied in connection with the conjecture of Gy\'arf\'as~\cite{Gyarfas} and Sumner~\cite{Sumner}: for each tree $T$, the class of $T$-free graphs is $\chi$-bounded. This is the class of $(P_5,C_5)$-free graphs. Every graph in this class is short-holed, since every hole of length at least six contains an induced $P_5$. Chudnovsky and Sivaraman~\cite{CS} proved that every $(P_5,C_5)$-free graph $G$ with at least one vertex satisfies $\chi(G)\leq 2^{\omega(G)-1}$. Brause, Gei{\ss}er and Schiermeyer~\cite{BGS} showed that this class has no linear binding function. Hence the same holds for odd-hole-free graphs. For $P_5$-free graphs, successive improvements on the exponential bounds for graphs with a forbidden induced path~\cite{Gyarfas,GHM,ELMM} led to near-polynomial bounds~\cite{SSS,N-1}. Nguyen~\cite{Nguyen} then proved that the class of $P_5$-free graphs is polynomially $\chi$-bounded. This gives a polynomial bound for $(P_5,C_5)$-free graphs. Sivaraman~\cite[Problem~9]{Sivaraman2020} asked for a quadratic bound for this class. In paper~\cite{CWX}, we proved that every $(P_5,C_5)$-free graph $G$ satisfies $\chi(G)\leq\omega(G)^2$.

Odd-hole-free graphs may contain arbitrarily long induced paths and arbitrarily long even holes. One way to bound their chromatic number is to ask how many parts are needed to reduce the clique number. Ho\`ang and McDiarmid conjectured that every odd-hole-free graph $G$ with at least one edge admits a partition into two sets, each of clique number less than $\omega(G)$ (see~\cite[12.14]{SS-survey}). By induction on $\omega(G)$, such a partition would give $\chi(G)\leq 2^{\omega(G)-1}$.

Scott and Seymour~\cite{SS} proved that every odd-hole-free graph $G$ satisfies $\chi(G)\leq 2^{2^{\omega(G)+2}}/(48(\omega(G)+2))$. In this paper, we bound the number of parts needed to reduce the clique number in the last level of a levelling satisfying the parent rule. We use this bound to improve the doubly exponential bound of Scott and Seymour as follows.

\begin{theorem}\label{main}
Every odd-hole-free graph $G$ satisfies $\chi(G)\leq 2^{4\omega(G)(\log_2\omega(G))^2}$.
\end{theorem}

The exponent in Theorem~\ref{main} is $o(\omega(G)^2)$, since $(\log_2\omega(G))^2/\omega(G)$ tends to zero. Thus Theorem~\ref{main} also improves the bound of Scott and Seymour~\cite[12.13]{SS-survey} for short-holed graphs when $\omega(G)$ is sufficiently large.

Suppose that every induced subgraph of $G$ with clique number less than $\omega(G)$ is $n$-colorable. Scott and Seymour~\cite[4.2, 4.3 and 5.1]{SS} use the parent rule and the parity of induced paths to study the last three levels of a levelling. They choose a suitable levelling which can be partitioned by at most $2n\omega(G)$ stable sets such that the neighbors of each stable set in the last level need at most $2n$ colors, and so this gives a chromatic number bound of $4\omega(G)n^2$ for the last level.

We use the same parent rule and the same comparison of paths above and below a level. Our aim is to partition the last level into sets of smaller clique number before we apply the coloring bound $n$. The key proof technique is the following partition result. Let $A,B$ be disjoint vertex sets in an odd-hole-free graph $G$, and let $k=\omega(A)\geq 1$. Suppose that $A$ covers $B$ and every induced path through $B$ with nonadjacent ends in $A$ has even length. We prove that $B$ can be partitioned into at most $k^{2\log_2 k+2}$ sets such that every nonempty clique in each set has a common neighbor in $A$. Consequently, each set has clique number less than $\omega(G)$. Since the bound on the number of parts depends only on $k$, we can color each part with at most $n$ colors and obtain a bound on $\chi(B)$ that is linear in $n$. We use cliques of parents to separate out the vertices that prevent us from using the same parts on consecutive distance levels. This gives a bound of $624\omega(G)^{2\log_2\omega(G)+3}n$ for $\chi(G)$ when $\omega(G)\geq4$, which is linear in $n$.

\section{Proof of Theorem~\ref{main}}

Let $G$ be a graph.  Let $A,B$ be disjoint subsets of $V(G)$.
We call $(A,B)$ an \emph{even-path covering pair} if $A$ covers $B$ and every induced path with nonadjacent ends in $A$ and all internal vertices in $B$ has even length.

Let $(A,B)$ be an even-path covering pair. There is a partition $B=B_1\cup\cdots\cup B_r$ such that every nonempty clique in each $B_i$ has a common neighbor in $A$. Indeed, the partition into singletons has this property since $A$ covers $B$.
For $B=\emptyset$ we allow the empty partition.
Let $\nu(A,B)$ be the minimum number of parts in a partition of $B$ with this property.

\begin{observation}\label{obs:indices}
Let $(A,B)$ be an even-path covering pair in an odd-hole-free graph $G$. Then the following hold.
\begin{enumerate}
\item[(i)] $\nu(A,\emptyset)=0$. For $B'\subseteq B$, the pair $(A,B')$ is an even-path covering pair and $\nu(A,B')\le\nu(A,B)$. Each part $B_i$ of a partition as above satisfies $\omega(B_i)<\omega(G)$ if $G$ is nonempty.
\item[(ii)] If $B=\bigcup_{i=1}^t C_i$ with $t\ge1$, then $\nu(A,B)\le\sum_{i=1}^t\nu(A,C_i)$. If the $C_i$ are pairwise anticomplete, then $\nu(A,B)=\max_{1\le i\le t}\nu(A,C_i)$.
\item[(iii)] For a nonempty clique $Q$ of $G[B]$ and nonadjacent $a,a'\in A$, either $N_Q(a)\subseteq N_Q(a')$ or $N_Q(a')\subseteq N_Q(a)$. If a stable set $S\subseteq A$ covers $Q$, then some $a\in S$ is complete to $Q$.
\item[(iv)] $\nu(A,B)\le\chi(A)$. In particular, if $G[A]$ is $k$-colorable, then $\nu(A,B)\le k$.
\end{enumerate}
\end{observation}
\begin{proof}
It is easy to verify (i) and (ii). For (iii), suppose the two sets are incomparable. Take $b\in N_Q(a)\sm N_Q(a')$ and $b'\in N_Q(a')\sm N_Q(a)$. Then $abb'a'$ is an induced path of length three, a contradiction.  If $S$ covers $Q$, there exists $a\in S$ such that $N_Q(a)=Q$.

For (iv), partition $A$ into $\chi(A)$ stable sets: $S_1,\cdots,S_{\chi(A)}$. Let $B_1=N_{B}(S_1)$, and for each $i\in \{2,\cdots,\chi(A)\}$, let $B_i=N_B(S_i)\setminus(B_{1}\cup\cdots\cup B_{i-1})$. Since $A$ covers $B$, $(B_1,\cdots,B_{\chi(A)})$ is a partition of $B$. By (iii), for each clique $Q$ of $B_i$, there is $a\in S_i$ that is complete to $Q$, and so $\nu(A,B)\le\chi(A)$.
\end{proof}

A \emph{cograph} is a graph containing no induced $P_4$. We use the
following well-known property of cographs. 

\begin{lemma}[{\cite[3.2]{SS}}]\label{cotree}
Let $J$ be a cograph with at least two vertices. Then $V(J)$ can
be partitioned into two nonempty sets $T_1,T_2$ such that $T_1$
is complete or anticomplete to $T_2$.
\end{lemma}

\begin{lemma}[Scott and Seymour {\cite[4.1]{SS}}]\label{sspar}
Let $\lev$ be a levelling in a graph $G$ such that $L_d$ is stable and the parent
rule holds at $L_i$ for $1\leq i\leq d-1$. Suppose that, for every
two distinct vertices of $L_d$, all induced paths between them
with interior in $L_0\cup\cdots\cup L_{d-1}$ have the same parity.
Let $J$ be the graph on $L_d$ in which two vertices are adjacent
if there is such a path of odd length between them. Then $J$ is a
cograph.
\end{lemma}

\begin{lemma}[Scott and Seymour {\cite[5.1]{SS}}, with $\ell=1$]\label{ssclean}
Let $\lev$ be a levelling in a graph $G$ with no odd hole.
There is a levelling $(M_0,\ldots,M_d)$ in $G$ such that
$\chi(M_d)\ge\chi(L_d)/6$ and the parent rule holds at $M_i$
for $0\leq i\leq d-2$.
\end{lemma}

\begin{observation}\label{obs:paths}
Let $G$ be a graph. If two induced $uv$ paths in $G$ have nonadjacent ends $u,v$ and disjoint, anticomplete interiors, their union is a hole. If $G$ is odd-hole-free, the two paths have the same parity.  Let $\lev$ be a levelling in $G$. For any two nonadjacent vertices $u,v\in L_i$, where $1\le i\le d$, there is a ceiling-$uv$-path.
\end{observation}

\begin{lemma}\label{choice}
Let $G$ be a graph and let $k,s$ be positive integers. Let $Y\subs V(G)$ with $\omega(Y)\leq k$, and let $J$ be a graph
with a proper coloring in $s$ colors. For each $y\in Y$, let
$R(y)$ be a nonempty subset of $V(J)$. Suppose that whenever
$i\in R(y)\sm R(z)$ and $j\in R(z)\sm R(y)$,
we have $yz\in E(G)$ if and only if $ij\in E(J)$.
There is a stable set $I$ of $J$ such that, for
$Y^*=\{y\in Y:R(y)\cap I\ne\emptyset\}$, the following hold.
\begin{itemize}
\item For every nonempty clique $Q$ of $G[Y^*]$, there is an
$i\in I$ belonging to $R(y)$ for every $y\in Q$.
\item $Y\sm Y^*$ is the union of at most $s$ sets of clique number
at most $\lfloor k/2\rfloor$.
\end{itemize}
\end{lemma}

\begin{proof}
Let $S$ be a stable set of $J$ and let $Q$ be a nonempty clique of $G[Y]$. For any $y,z\in Q$ we have $S\cap R(y)\subseteq S\cap R(z)$ or $
S\cap R(z)\subseteq S\cap R(y)$.
Otherwise choose $i\in S\cap(R(y)\sm R(z))$ and $j\in S\cap(R(z)\sm R(y))$.
Since $yz\in E(G)$, the hypothesis gives $ij\in E(J)$, contrary to the stability of $S$.
Thus we may write $Q=\{y_1,\ldots,y_t\}$ so that $ S\cap R(y_1)\subseteq S\cap R(y_2)\subseteq\cdots\subseteq S\cap R(y_t)$.
If all these sets are nonempty, any $i\in S\cap R(y_1)$ belongs to $R(y)$ for every $y\in Q$.

Let $S_1,\ldots,S_s$ be the color classes of a proper $s$-coloring of $J$. Let $Y_i$ consist of the
vertices $y$ for which $i$ is the least index with $R(y)\cap S_i$
nonempty. For $x\in S_i$ put $D_x=\{y\in Y_i:x\in R(y)\}$.
Call $x$ large if $\omega(D_x)>k/2$. Starting with $I=\emptyset$,
consider $S_s,S_{s-1},\ldots,S_1$ in this order. When considering
$S_i$, add to $I$ every large vertex of $S_i$ with no neighbor
already in $I$. Since $S_i$ is stable, all these vertices may be added at once. Thus $I$ remains stable, and so the first assertion
follows from the preceding paragraph.

Let $Q$ be a nonempty clique in $Y_i\sm Y^*$. Some $x\in S_i$
satisfies $Q\subs D_x$. If $x$ is not large, the desired bound
holds. Otherwise $x\notin I$, so $x$ has a large neighbor
$z\in I\cap S_j$ with $j>i$. For $y\in Q$ we have $z\notin R(y)$ since $y\notin Y^*$.
For $y'\in D_z\subseteq Y_j$ we have $x\notin R(y')$ since
$i<j$. Thus $x$ and $z$
belong to the two opposite differences of $R(y)$ and $R(y')$. By the hypothesis, $Q$ is complete to $D_z$.
Thus $|Q|+\omega(D_z)\leq k$ and $|Q|<k/2$. This proves the second
assertion.
\end{proof}

Let $G$ be an odd-hole-free graph. A levelling $\lev$ in $G$ is called a \emph{good levelling} if $d\ge2$ and its last three levels $X=L_{d-2}$, $Y=L_{d-1}$ and $Z=L_d$ satisfy that $G[Z]$ is connected, $Z$ covers $Y$, and $(Y,Z)$ is an even-path covering pair.

\begin{lemma}\label{obs:opposite}
Let $X,Y,Z$ be the last three levels of a good levelling in an odd-hole-free graph $G$.
Let $x_1,x_2$ be distinct vertices of $X$, and let $Y_1=N_Y(x_1)\sm N_Y(x_2)$ and $Y_2=N_Y(x_2)\sm N_Y(x_1)$.
If $x_1\sim x_2$, then $Y_1$ is complete to $Y_2$.
Otherwise, for every ceiling-$x_1x_2$-path $P$, $Y_1$ is complete to $Y_2$ if $P$ has odd length, and $Y_1$ is anticomplete to $Y_2$ if $P$ has even length. In particular,  $Y_1$ is either complete or anticomplete to $Y_2$.
\end{lemma}
\begin{proof}
It suffices to consider arbitrary vertices $y_1\in Y_1$, $y_2\in Y_2$.
If $y_1y_2\in E(G)$, let $Q$ be the edge $y_1y_2$; otherwise, let $Q$ be a shortest $y_1y_2$ path with interior in $Z$.
Such a path exists since $G[Z]$ is connected and $Z$ covers $\{y_1,y_2\}$.
In the latter case, $Q$ is induced and has even length since $(Y,Z)$ is an even-path covering pair.

Adjoin $x_1$ and $x_2$ to the respective ends of $Q$.
The only possible chord is $x_1x_2$.
If $x_1x_2\in E(G)$ and $y_1y_2\notin E(G)$, then $x_1y_1Qy_2x_2x_1$ is an odd hole, a contradiction.
Thus $Y_1$ is complete to $Y_2$ when $x_1x_2\in E(G)$.

Suppose that $x_1x_2\notin E(G)$. We have obtained a floor-$x_1x_2$-path $x_1y_1Qy_2x_2$ whose length is odd if and only if $y_1y_2\in E(G)$.
By Observation~\ref{obs:paths}, every ceiling-$x_1x_2$-path $P$ has the same parity as the floor path. This proves the lemma.
\end{proof}

A set $S$ is \emph{inclusion-minimal} with respect to a property if $S$ has the property and no set $T\subsetneq S$ has it. In particular, an inclusion-minimal member of a family $\mathcal F$ contains no other member of $\mathcal F$.

\begin{lemma}\label{rep}
Let $G$ be an odd-hole-free graph and let $X,Y,Z$ be the last three levels of a good levelling in $G$.
Let $Y'\subseteq Y$, and let $X'$ be inclusion-minimal in $X$ covering $Y'$. For each $x\in X'$ choose $y_x\in Y'$ with
$N_{X'}(y_x)=\{x\}$. The graph $J$ on $X'$ in which $xx'$ is an edge
exactly when $y_xy_{x'}\in E(G)$ is a cograph. For each $y\in Y'$, let $R(y)=N_{X'}(y)$. Then for every $i\in R(y)\setminus R(z)$ and every $j\in R(z)\setminus R(y)$, where $y,z\in Y'$, $yz\in E(G)$ if and only if $ij\in E(J)$. Moreover, every stable set in $J$
is stable in $G$ and for any two distinct vertices $x,x'$ in it, every ceiling-$xx'$-path has even length.
\end{lemma}
\begin{proof}
For each $x\in X'$, the set $X'\sm\{x\}$ does not cover $Y'$, so there exists $y_x\in Y'$ such that  $N_{X'}(y_x)=\{x\}$. Let $y,z\in Y'$ and $i\in R(y)\setminus R(z)$ and  $j\in R(z)\setminus R(y)$. So there are two vertices $y_i,y_j\in Y'$ such that $N_{X'}(y_i)=\{i\}$ and $N_{X'}(y_j)=\{j\}$. Now $y,y_i\in N_{Y'}(i)\setminus N_{Y'}(j)$ and $z,y_j\in N_{Y'}(j)\setminus N_{Y'}(i)$. By Lemma~\ref{obs:opposite}, $N_{Y'}(i)\setminus N_{Y'}(j)$ is either complete or anticomplete to $N_{Y'}(j)\setminus N_{Y'}(i)$. So $yz\in E(G)$ if and only if $y_iy_j\in E(G)$, and by the definition of $J$, $y_iy_j\in E(G)$ if and only if $ij\in E(J)$.

Let $x,x'\in X'$. If $xx'\notin E(J)$, then $y_xy_{x'}\notin E(G)$, so Lemma~\ref{obs:opposite} gives $xx'\notin E(G)$ and every ceiling-$xx'$-path is even.

Suppose that $x_1x_2x_3x_4$ is an induced path in $J$. Then $y_{x_1}y_{x_2}y_{x_3}y_{x_4}$ is an induced path in $G$. Since $N_{X'}(y_{x_i})=\{x_i\}$ for each $i$, the path $x_1y_{x_1}y_{x_2}y_{x_3}y_{x_4}x_4$ is induced.
It closes with an even ceiling-$x_1x_4$-path to give an odd hole.
\end{proof}

For a graph $J$, we call a nonempty set $S\subseteq V(J)$ a \emph{homogeneous set} of $J$ if every vertex in $V(J)\setminus S$ is pure to $S$. Unlike the convention that requires a homogeneous set to have at least two vertices and to satisfy $S\subsetneq V(J)$, we allow $|S|=1$ and $S=V(J)$. 

A homogeneous set $S$ of $J$ is \emph{proper} if $S\subsetneq V(J)$. A proper homogeneous set $S$ is a \emph{maximal proper homogeneous set} if there is no homogeneous set $T$ of $J$ with $S\subsetneq T\subsetneq V(J)$.

\begin{observation}\label{homfacts}
Let $S,T$ be homogeneous sets of a graph $J$. If $S$ and $T$ are incomparable, then $S\setminus T$, $T\setminus S$ and $S\cap T$ are pairwise complete or pairwise anticomplete. If $S\cap T\ne\emptyset$, then $S\cup T$ is a homogeneous set of $J$.
\end{observation}
\begin{proof}
Suppose that $S$ and $T$ are incomparable. Choose $x\in S\setminus T$ and $y\in T\setminus S$. If $x\sim y$, then $x$ is complete to $T$ and $y$ is complete to $S$. Thus $S\setminus T$ is complete to $y$ and hence complete to $T$. Similarly, $T\setminus S$ is complete to $S$. It follows that the three sets are pairwise complete. If $x\not\sim y$, the same argument gives pairwise anticompleteness.

Now suppose that $S\cap T\ne\emptyset$. Choose $w\in S\cap T$. Each $v\in V(J)\setminus(S\cup T)$ is complete to both $S$ and $T$ if $v\sim w$, and anticomplete to both otherwise. Thus $S\cup T$ is a homogeneous set of $J$.
\end{proof}

\begin{lemma}\label{rep-general}
Let $G$ be an odd-hole-free graph and let $X,Y,Z$ be the last three levels of a good levelling in $G$. Let $k$ be a positive integer with $\omega(X\cup Y)\le k$.
Let $Y'\subseteq Y$ and let $m$ be a positive integer. Suppose that for each $y\in Y'$, $N_X(y)$ contains a clique of size $m$.
Then there exists a graph $J$ with $\chi(J)\le (m+1)k$ satisfying that for each $i\in V(J)$, there exists an $m$-clique $Q_i$ in $G[X]$, and these cliques can be chosen so that for each $y\in Y'$ there is a nonempty set $R(y)\subseteq V(J)$ with $Q_i\subseteq N_X(y)$  for every $i\in R(y)$. Moreover, let $y,z\in Y'$. For every $i\in R(y)\setminus R(z)$ and every $j\in R(z)\setminus R(y)$,  $yz\in E(G)$ if and only if $ ij\in E(J)$.
\end{lemma}

\begin{proof}
If $Y'=\emptyset$, take $J$ with $V(J)=\emptyset$. Suppose that $Y'\ne\emptyset$. For each inclusion-minimal member of the family $\{N_X(y):y\in Y'\}$, choose exactly one vertex $u\in Y'$ whose set of neighbors in $X$ is that member; and let $D$ be the subgraph of $G$ induced by the chosen vertices. Clearly, if $u,v$ are distinct vertices of $D$, then $N_X(u)$ and $N_X(v)$ are incomparable.

We first prove the assertion for $V(D)$ (instead of $Y'$) by induction on $|V(D)|$, with the stronger bound $\chi(J)\le(m+1)\omega(D)$. Write $L(u)$ for the set assigned to $u\in V(D)$. Thus we require $Q_i\subseteq N_X(u)$ for each $i\in L(u)$, and for all $u,v\in V(D)$, $i\in L(u)\setminus L(v)$ and $j\in L(v)\setminus L(u)$, we require $uv\in E(G)$ if and only if $ij\in E(J)$.

If $V(D)=\{u\}$, let $J$ have just one vertex $i$, let $L(u)=\{i\}$ and choose any $m$-clique $Q_i$ in $N_X(u)$. Now suppose that $|V(D)|\ge2$ and that the assertion holds for every nonempty proper induced subgraph of $D$.

Suppose that $D$ or $\overline D$ is disconnected. Let $W_1,\ldots,W_t$ be the vertex sets of the components of $D$ if $D$ is disconnected or $\overline{D}$ if $\overline{D}$ is disconnected. By induction applied to each $D[W_p]$, we obtain graphs $J_p$ on disjoint vertex sets. Keep the sets $L(u)$ and cliques given by induction. If $D$ is disconnected, take the disjoint union of the $J_p$; otherwise make each $J_p$ complete to every other $J_q$, and let $J$ be the resulting graph.  Let $u\in W_p$, $v\in W_q$, where $p,q\in \{1,\cdots,t\}$, and let $i\in L(u)\setminus L(v)$ and $j\in L(v)\setminus L(u)$. Suppose $p\ne q$. In the first case neither $uv$ nor $ij$ is an edge of its respective graph. In the second case both are edges. If $p=q$, then by induction, $uv\in E(G)$ if and only if $ij\in E(J)$.
In the first case $\chi(J)=\max_p\chi(J_p)$ and $\omega(D)=\max_p\omega(D[W_p])$. In the second case $\chi(J)=\sum_{p}\chi(J_p)$ and $\omega(D)=\sum_{p}\omega(D[W_p])$. Thus $\chi(J)\le(m+1)\omega(D)$ in either case.

Suppose now that $D$ and $\overline{D}$ are connected and $|V(D)|\ge2$.

\begin{claim}\label{C-parts}
The maximal proper homogeneous sets of $D$ form a partition of $V(D)$.
Let $K$ be the subgraph of $D$ induced by choosing exactly one vertex from each maximal proper homogeneous set of $D$.
Then $K$ and $\overline K$ are connected, and every proper homogeneous set of $K$ is a set of size one.
\end{claim}
\begin{proof}
Every vertex belongs to a maximal proper homogeneous set since each vertex is a proper homogeneous set of $D$.
Suppose that there are two distinct maximal proper homogeneous sets $A,B$ with $A\cap B\ne\emptyset$.
Since $A$ and $B$ are distinct and maximal, they are incomparable. By Observation~\ref{homfacts}, $A\cup B$ is a homogeneous set of $D$, and $A\setminus B$, $B\setminus A$ and $A\cap B$ are pairwise complete or pairwise anticomplete. By maximality, $A\cup B=V(D)$. Since $A\setminus B$, $B\setminus A$ and $A\cap B$ are pairwise complete or pairwise anticomplete, one of $\overline D$ and $D$ is disconnected, a contradiction. This proves the partition assertion.

Since both $D$ and $\overline D$ are connected, both $K$ and $\overline K$ are connected. By maximality, $K$ has no proper homogeneous set of size at least two. 
\end{proof}

Let $K$ be as in Claim~\ref{C-parts} and for each $p\in V(K)$, let $D_p$ denote the maximal proper homogeneous set of $D$ containing $p$.
In this induction step let $X_0=N_X(V(D))$. By Lemma~\ref{cotree} and Claim~\ref{C-parts}, $K$ contains an induced $P_4$. Let
$u_1u_2u_3u_4$ be an induced $P_4$ in $K$.

For $x\in X_0$ let $T_x=\{r\in\{1,2,3,4\}:x\in N_X(u_r)\}$.
For distinct $x,z\in X_0$, Lemma~\ref{obs:opposite} implies that $\{u_r:r\in T_x\sm T_z\}$ is complete or anticomplete to $\{u_s:s\in T_z\sm T_x\}$. For each $1\leq r\ne s\leq 4$, there is an $x\in X_0$ with $r\in T_x$
and $s\notin T_x$ by the definition of $D$.

\begin{claim}\label{C-path}
Let $x\in X_0$. If $T_x\ne\emptyset$, then $|T_x|\ge3$.
\end{claim}
\begin{proof}
We first prove three statements about vertices of $X_0$.
\begin{equation}\tag{1}\label{tx14}
\text{There are no }a,b\in X_0\text{ such that }T_a=\{1\}\text{ and }T_b=\{4\}.
\end{equation}
Suppose that such vertices $a,b$ exist. Since $u_1u_4\notin E(G)$,
Lemma~\ref{obs:opposite} implies that $a,b$ are nonadjacent and every
ceiling-$ab$-path has even length. The path $au_1u_2u_3u_4b$ is induced
and has length five. Together with a ceiling-$ab$-path it forms an odd
hole. This proves \eqref{tx14}.

\begin{equation}\tag{2}\label{tx12}
\mbox{If there is}~a\in X_0\text{ with }T_a=\{1\}~
\mbox{then there is}~b\in X_0\text{ with }T_b=\{2\}.
\end{equation}
Let $a\in X_0$ satisfy $T_a=\{1\}$. By the choice of $D$, the sets
$N_X(u_2)$ and $N_X(u_1)$ are incomparable. Choose
$b\in N_X(u_2)\setminus N_X(u_1)$. Then $b\in X_0$, $2\in T_b$ and
$1\notin T_b$. 
Since $u_1u_2\in E(G)$, Lemma~\ref{obs:opposite} implies that $u_1$
is complete to $\{u_i:i\in T_b\}$. The only neighbor of $u_1$ on
the path is $u_2$. Hence $T_b=\{2\}$, proving \eqref{tx12}.

\begin{equation}\tag{3}\label{tx24}
\mbox{If there is}~a\in X_0\text{ with }T_a=\{2\}~
\mbox{then there is}~b\in X_0\text{ with }T_b=\{4\}.
\end{equation}
Let $a\in X_0$ satisfy $T_a=\{2\}$. Since $N_X(u_4)$ and $N_X(u_2)$
are incomparable, choose $b\in N_X(u_4)\setminus N_X(u_2)$.
Then $b\in X_0$, $4\in T_b$ and $2\notin T_b$. 
Since $u_2u_4\notin E(G)$, Lemma~\ref{obs:opposite} implies that
$u_2$ is anticomplete to $\{u_i:i\in T_b\}$. As $u_2$ is adjacent
to both $u_1$ and $u_3$, we have $T_b=\{4\}$. This proves \eqref{tx24}.

We now return to $x$. If $T_x=\{1\}$, then by \eqref{tx12} there is
a vertex $z\in X_0$ with $T_z=\{2\}$. By \eqref{tx24} there is a
vertex $z'\in X_0$ with $T_{z'}=\{4\}$. Now $x,z'$ contradict
\eqref{tx14}. Thus $T_x\ne\{1\}$. By symmetry, $T_x\ne\{4\}$. Since $x$ was arbitrary, no
vertex of $X_0$ has the set $\{4\}$. Hence \eqref{tx24} excludes
$T_x=\{2\}$. By symmetry again $T_x\ne\{3\}$.
Consequently, for every $a\in X_0$, if $T_a\ne\emptyset$, then $|T_a|\ge2$.

We next exclude sets of size two. First we prove that
\begin{equation}\tag{4}\label{txcross}
\text{there are no }a,b\in X_0\text{ with }T_a=\{1,2\}\text{ and }T_b=\{3,4\}.
\end{equation}
Otherwise, Lemma~\ref{obs:opposite} implies that $\{u_1,u_2\}$ is
complete or anticomplete to $\{u_3,u_4\}$. This is impossible since
$u_2u_3\in E(G)$ and $u_1u_4\notin E(G)$. This proves \eqref{txcross}.

Let $r,t,s,l$ be distinct indices in $\{1,2,3,4\}$ such that $u_r$
is adjacent to exactly one of $u_s,u_l$. We prove that
\begin{equation}\tag{5}\label{txswap}
\mbox{if there is}~a\in X_0\text{ with }T_a=\{r,t\}~
\mbox{then there is}~b\in X_0\text{ with }T_b=\{t,s\}.
\end{equation}
Let $a\in X_0$ satisfy $T_a=\{r,t\}$. Since $N_X(u_s)$ and $N_X(u_r)$
are incomparable, choose $b\in N_X(u_s)\setminus N_X(u_r)$.
Then $b\in X_0$, $s\in T_b$ and $r\notin T_b$. If $l\in T_b$, then
$r\in T_a\setminus T_b$ and $s,l\in T_b\setminus T_a$.
By Lemma~\ref{obs:opposite}, $u_r$ is complete or anticomplete to
$\{u_s,u_l\}$, a contradiction. Thus $s\in T_b\subseteq\{t,s\}$.
Since $T_b$ cannot have size one, $T_b=\{t,s\}$. This proves \eqref{txswap}.

We use \eqref{txswap} to prove that
\begin{equation}\tag{6}\label{txend}
\mbox{if there is}~a\in X_0\text{ with }T_a=\{1,2\}~
\mbox{then there is}~b\in X_0\text{ with }T_b=\{3,4\}.
\end{equation}
Suppose $T_a=\{1,2\}$ for some $a\in X_0$. Since $u_2\sim u_3$  and $u_2\not\sim u_4$,  \eqref{txswap} with $r=2$ and $s=3$
gives a vertex $c\in X_0$ with $T_c=\{1,3\}$. Since $u_1\sim u_2$ and $u_1\not\sim u_4$, applying \eqref{txswap} to $c$ with
$r=1$ and $s=4$ gives a vertex $b\in X_0$ with $T_b=\{3,4\}$.
This proves \eqref{txend}.

By \eqref{txcross} and \eqref{txend} and symmetry, no vertex of $X_0$ has the set
$\{1,2\}$ or $\{3,4\}$. 
Now suppose $|T_x|=2$. If $T_x=\{1,3\}$, then \eqref{txswap} with
$r=1$ and $s=4$ gives a vertex $b\in X_0$ with $T_b=\{3,4\}$,
a contradiction. By symmetry, $T_x\ne\{2,4\}$.
If $T_x=\{1,4\}$, apply \eqref{txswap} with $r=4$ and $s=2$. We obtain a vertex
$b\in X_0$ with $T_b=\{1,2\}$, a contradiction.
Finally, if $T_x=\{2,3\}$, apply \eqref{txswap} with $r=3$ and $s=1$; again we obtain a
vertex $b\in X_0$ with $T_b=\{1,2\}$, a contradiction.
Thus $|T_x|\ne2$. Since $|T_x|\ne1$, it follows that $|T_x|\ge3$
whenever $T_x\ne\emptyset$.
\end{proof}

\begin{claim}\label{C-nonempty}
For every $x\in X_0$, we have $T_x\ne\emptyset$.
\end{claim}
\begin{proof}
Let $U=\{u_1,u_2,u_3,u_4\}$ and let $M=\{v\in V(D):T_x\ne\emptyset\text{ for every }x\in N_X(v)\}$. Clearly $U\subseteq M$. We first prove that
\begin{equation}\label{eq:pure-four}
 \text{every }t\in V(D)\setminus M\text{ is either complete or anticomplete to }U.
\end{equation}
Let $t\in V(D)\setminus M$. By the definition of $M$, there exists
$z\in N_X(t)$ with $T_z=\emptyset$. Thus $z\sim t$ and has no neighbor in $U$.
For each $r\in\{1,2,3,4\}$, we have $u_r\ne t$.
Since $N_X(u_r)$ and $N_X(t)$ are incomparable by the definition of $D$, we may choose
$a_r\in N_X(u_r)\setminus N_X(t)$. Let $U_r=\{u_i:i\in T_{a_r}\}$.
Then $u_r\in U_r$, and hence $|U_r|\ge3$ by Claim~\ref{C-path}.

For each $r\in\{1,2,3,4\}$, the vertices $a_r$ and $z$ are distinct.
Every vertex of $U_r$ is adjacent to $a_r$ and nonadjacent to $z$. Thus $U_r\subseteq N_Y(a_r)\setminus N_Y(z)$ and $ t\in N_Y(z)\setminus N_Y(a_r)$.
By Lemma~\ref{obs:opposite}, $t$ is either complete or anticomplete to $U_r$.
For each $r\in\{1,2,3,4\}$, both $U_1$ and $U_r$ contain at least three of the four vertices of $U$.
Thus they have a common vertex. If $t$ is complete to $U_1$, it is adjacent to this
common vertex and so is complete to $U_r$. If $t$ is anticomplete to $U_1$, it is
nonadjacent to this common vertex and so is anticomplete to $U_r$.
Since $u_r\in U_r$ for each $r$, we have $\bigcup_{r=1}^4 U_r=U$.
This proves~\eqref{eq:pure-four}. We next prove that
\begin{equation}\label{eq:homogeneous-M}
 M\text{ is a homogeneous set of }D.
\end{equation}
We may suppose $M\ne V(D)$.  Let $t\in V(D)\setminus M$ and choose $z\in N_X(t)$ with $T_z=\emptyset$ as above.
Let $v\in M$. Since $v\ne t$, the incomparability of $N_X(v)$ and $N_X(t)$
allows us to choose $a\in N_X(v)\setminus N_X(t)$.
Since $v\in M$ and $a\in N_X(v)$, we have $T_a\ne\emptyset$. Choose $i\in T_a$.
Then $a$ is adjacent to both $v$ and $u_i$. Since $T_z=\emptyset$, $z\not\sim u_i$. Also $z\not\sim v$, for otherwise $v\in M$ would imply
$T_z\ne\emptyset$. Consequently, $\{v,u_i\}\subseteq N_Y(a)\setminus N_Y(z)$ and $t\in N_Y(z)\setminus N_Y(a)$.
By Lemma~\ref{obs:opposite}, $t\sim v$ if and only if $t\sim u_i$.
By~\eqref{eq:pure-four}, either $t$ is complete to $U$, in which case $t\sim v$, or $t$ is anticomplete to $U$, in which case $t\not\sim v$.
Since $v$ was arbitrary in $M$, $t$ is complete or anticomplete to $M$.
This holds for every $t\in V(D)\setminus M$, proving~\eqref{eq:homogeneous-M}.

By Claim~\ref{C-parts} and (\ref{eq:homogeneous-M}), we have that $M=V(D)$ because $U\subseteq M$. 
By the definition of $M$, $T_x\ne\emptyset$.
\end{proof}

\begin{claim}\label{four-reps}
Let $v_1v_2v_3v_4$ be an induced $P_4$ in $D$ such that $v_1,v_2,v_3,v_4$ belong to four distinct maximal proper homogeneous sets of $D$. Then for every $x\in X_0$, $|N_G(x)\cap\{v_1,v_2,v_3,v_4\}|\ge3$.
\end{claim}
\begin{proof}
For each $r\in\{1,2,3,4\}$, let $p_r$ be the unique vertex of $K$ such that $v_r\in D_{p_r}$ (recall that we use $D_p$ to denote the maximal homogeneous set of $D$ containing $p$ in $K$). Let $K'=D[(V(K)\setminus\{p_1,p_2,p_3,p_4\})\cup\{v_1,v_2,v_3,v_4\}]$.
Since $p_1,p_2,p_3,p_4$ are distinct, $K'$ contains exactly one vertex of each maximal proper homogeneous set of $D$. Thus $K'$ satisfies Claim~\ref{C-parts}, and $v_1v_2v_3v_4$ is an induced $P_4$ in $K'$.

Let $x\in X_0$ and let $T'_x=\{r\in\{1,2,3,4\}:x\sim v_r\}$. Since the choice of $K$ and the induced $P_4$ in $K$ was arbitrary, we may apply Claims~\ref{C-path} and~\ref{C-nonempty} to $K'$ and $v_1v_2v_3v_4$. By Claim~\ref{C-nonempty}, $T'_x\ne\emptyset$. Thus by Claim~\ref{C-path}, $|N_G(x)\cap\{v_1,v_2,v_3,v_4\}|=|T'_x|\ge3$.
\end{proof}

\begin{claim}\label{C-miss}
Let $x\in X_0$. There is at most one $p\in V(K)$ such that $x$ is not complete to $D_p$.
\end{claim}
\begin{proof}
Let $F$ be the graph with $V(F)=V(K)$ in which distinct vertices $p,q$ are adjacent if and only if there exists $a\in X_0$ which is complete to neither $D_p$ nor $D_q$.
We first prove that
\begin{equation}\label{distinguish}
 \mbox{if $pq\in E(F),\ tp\in E(K),\ tq\notin E(K),\ t\ne q$, then 
 	$tp,tq\in E(F)$.}
\end{equation}
Choose $a\in X_0$, $u\in D_p$ and $v\in D_q$ such that $a\not\sim u$ and $a\not\sim v$. Let $w\in D_t$. Then $w\sim u$ and $w\not\sim v$. If $a\not\sim w$, then $tp,tq\in E(F)$ by the definition of $F$. So we may assume $a\sim w$. Since $N_X(u)$ and $N_X(w)$ are incomparable, choose $b\in N_X(u)\setminus N_X(w)$. If $b\sim v$, then $\{u,v\}\subseteq N_Y(b)\setminus N_Y(a)$ and $w\in N_Y(a)\setminus N_Y(b)$. By Lemma~\ref{obs:opposite}, $w\sim u$ if and only if $w\sim v$, a contradiction. Thus $b\not\sim v$. Since $b\not\sim w$, we have $tq\in E(F)$. Similarly, choosing $c\in N_X(v)\setminus N_X(w)$ gives $c\not\sim u$ and hence $tp\in E(F)$. This proves~\eqref{distinguish}.

We next prove that
\begin{equation}\label{component-pure}
 \text{the vertex set of each component of }F\text{ is a homogeneous set of }K.
\end{equation}
Let $S$ be the vertex set of a component of $F$. We may suppose $S\ne V(K)$. Let $t\in V(K)\setminus S$. For each edge $pq$ of $F[S]$, $t$ is adjacent in $K$ to both or neither of $p,q$, for otherwise~\eqref{distinguish} gives $t\in S$. Since $F[S]$ is connected, $t$ is complete or anticomplete to $S$ in $K$. This proves~\eqref{component-pure}.

We next prove that the set of vertices of every induced $P_4$ in $K$ forms a stable set in $F$. Let $p_1p_2p_3p_4$ be an induced $P_4$ in $K$. Suppose $p_ip_j\in E(F)$ for some $1\le i<j\le4$. By the definition of $F$, there exist $a\in X_0$, $v_i\in D_{p_i}$ and $v_j\in D_{p_j}$ such that $a\not\sim v_i$ and $a\not\sim v_j$. For each $r\in\{1,2,3,4\}\setminus\{i,j\}$ choose any $v_r\in D_{p_r}$.

Since the four maximal proper homogeneous sets $D_{p_1},D_{p_2},D_{p_3},D_{p_4}$ are pairwise disjoint, for distinct $r,s\in\{1,2,3,4\}$ we have $v_r\sim v_s$ if and only if $p_r\sim v_s$, and hence if and only if $p_r\sim p_s$. Thus $v_1v_2v_3v_4$ is an induced $P_4$ in $D$. By Claim~\ref{four-reps}, $a$ is adjacent to at least three of $v_1,v_2,v_3,v_4$, contrary to $a\not\sim v_i$ and $a\not\sim v_j$. So we have that \begin{equation}\label{e-11}
	\mbox{the set of vertices of every induced $P_4$ in $K$ forms a stable set in $F$.}
\end{equation}

Suppose that $F$ is connected. Let $p_1p_2p_3p_4$ be an induced $P_4$ in $K$ and let $w_0w_1\cdots w_s$ ($s\geq2$) be a path in $F$ with $w_0=p_1$ and $w_s=p_2$. We prove by induction on $r$ ($0\leq r\leq s-1$) that $w_rp_2p_3p_4$ is an induced $P_4$ in $K$. Clearly this holds for $r=0$. Suppose it holds for $r<s-1$. Since $w_rw_{r+1}\in E(F)$, we have $w_{r+1}\notin\{p_2,p_3,p_4\}$ by (\ref{e-11}). If some $p_j$ with $2\le j\le4$ is adjacent in $K$ to exactly one of $w_r,w_{r+1}$, then $p_jw_r\in E(F)$ by~\eqref{distinguish}, which contradicts (\ref{e-11}). Thus $w_{r+1}p_2p_3p_4$ is an induced $P_4$ in $K$. So $w_{s-1}p_2p_3p_4$ is an induced $P_4$ in $K$. By (\ref{e-11}), $w_{s-1}p_2\notin E(F)$, a contradiction.

Hence $F$ is disconnected. By~\eqref{component-pure} and Claim~\ref{C-parts},  $F$ has no edge, proving the claim.
\end{proof}

For each $p\in V(K)$ let $C_p=\{x\in X_0:x\text{ is not complete to }D_p\}$. By Claim~\ref{C-miss}, these sets are pairwise disjoint. We prove that for distinct $p,q\in V(K)$,
\begin{equation}\label{cpairs}
 \text{if }x\in C_p\text{ and }z\in C_q,\text{ then }x\sim z\text{ if and only if }p\sim q.
\end{equation}
Let $p,q\in V(K)$ be distinct, and let $x\in C_p$ and $z\in C_q$. Choose $u\in D_p$ and $v\in D_q$ such that $x\not\sim u$ and $z\not\sim v$. Since $z\notin C_p$ and $x\notin C_q$, we have $u\in N_Y(z)\setminus N_Y(x)$ and $v\in N_Y(x)\setminus N_Y(z)$. If $x\sim z$, then $u\sim v$ by Lemma~\ref{obs:opposite}. Suppose $x\not\sim z$. Let $p,q\in V(K)$ be distinct, and let $x\in C_p$ and $z\in C_q$. Choose $t\in V(K)\setminus\{p,q\}$ and $w\in D_t$. Since $x,z\notin C_t$, $xwz$ is a floor-$xz$-path. By Observation~\ref{obs:paths}, every ceiling-$xz$-path has even length. Hence $u\not\sim v$ by Lemma~\ref{obs:opposite}. Since $u\sim v$ if and only if $pq\in E(K)$, this proves~\eqref{cpairs}.

\medskip

Let $E=\{p\in V(K):\omega(X_0\setminus C_p)<m\}$ and $O=\{q\in V(K)\setminus E:E\subseteq N_K(q)\}$.
\begin{claim}\label{EO}
$E$ is a clique of $K$ and is complete to $O$ in $K$. For every $q\in V(K)\setminus(E\cup O)$ and every $m$-clique $Q$ in $X_0$, we have $C_q\cap Q=\emptyset$ and $D_q$ is complete to $Q$.
\end{claim}
\begin{proof}
It is certain that $N_X(u)$ contains an $m$-clique for every $u\in V(D)$. Let $Q$ be any $m$-clique in $X_0$. By the definition of $E$, $Q$ meets $C_p$ for every $p\in E$. Thus $E$ is a clique by~\eqref{cpairs}, and it is complete to $O$ by the definition of $O$. Let $q\in V(K)\setminus(E\cup O)$. Choose $p\in E$ with $pq\notin E(K)$. By~\eqref{cpairs}, $C_q$ is anticomplete to $C_p$. Since $Q$ meets $C_p$, it is disjoint from $C_q$. By the definition of $C_q$, $D_q$ is complete to $Q$.
\end{proof}

For each $p\in E$, since $D_p\subsetneq V(D)$, we may apply induction to $D[D_p]$. Let $J_p$ be the resulting graph and retain the sets $L(u)$ for $u\in D_p$ and the cliques $Q_i$ for $i\in V(J_p)$. We may suppose the graphs $J_p$ are pairwise disjoint. Let $D_O=\bigcup_{p\in O}D_p$. If $O=\emptyset$, let $J_O$ be the graph with $|V(J_O)|=0$. Suppose now that $O\ne\emptyset$. Let $Q$ be an $m$-clique in $X_0$ and let $I=\{p\in O:C_p\cap Q\ne\emptyset\}$.
Since the sets $C_p$ for $p\in O$ are pairwise disjoint, $|I|\le |Q|=m$.
For each $p\in I$, we have $p\notin E$, so $\omega(X_0\setminus C_p)\ge m$;  choose an $m$-clique $B_p$ in $X_0\setminus C_p$ for each $p\in I$. Let $\mathcal B=\{Q\}\cup\{B_p:p\in I\}$, $F_B=\{p\in O:C_p\cap B\ne\emptyset\}~(\mbox{for each}~B\in\mathcal B)$, and $F=\bigcup_{B\in\mathcal B}F_B$.
For each $B\in\mathcal B$,  $|F_B|\le m$, and~\eqref{cpairs} shows that $F_B$ is a clique of $K[O]$. Thus
\begin{equation}\label{familybound}
 |\mathcal B|\le m+1,\qquad
 |F|\le\sum_{B\in\mathcal B}|F_B|\le(m+1)\min\{m,\omega(D_O)\}.
\end{equation}

If $F\ne\emptyset$, let $J_O$ be a copy of $K[F]$ with a new label for each vertex: $\ell_p$ for each $p\in F$. Since $I=F_Q\subseteq F$, we may set
\[
 Q_{\ell_p}=
 \begin{cases}
 B_p & \text{if }p\in I,\\
 Q & \text{if }p\in F\setminus I.
 \end{cases}
\]
For each $p\in F$ and each $u\in D_p$, set $L(u)=\{\ell_p\}$, and so $Q_{\ell_p}\subseteq X_0\setminus C_p\subseteq N_X(u)$.

For each $p\in O\setminus F$ and $u\in D_p$, let $L(u)=V(J_O)$. Since $C_p$ is disjoint from every member of $\mathcal B$, $Q_i\subseteq N_X(u)$ for each $i\in L(u)$.
If $O\ne\emptyset$ and $F=\emptyset$, let $J_O$ have just one vertex $\ell$, let $Q_\ell=Q$ and let $L(u)=\{\ell\}$ for each $u\in D_O$. Since $Q$ meets none of the sets $C_p$ with $p\in O$, we have $Q\subseteq N_X(u)$.

Let $J$ be obtained from the disjoint graphs $J_O$ and all of $J_p$, $p\in E$, by making any two of them complete to each other. For each $q\in V(K)\setminus(E\cup O)$ and each $u\in D_q$, let $L(u)=V(J)$. By Claim~\ref{EO}, $Q_i\subseteq N_X(u)$ for every $i\in V(J)$, since each $Q_i$ is an $m$-clique in $X_0$. Clearly $|V(J)|\ne0$ since either $E\ne\emptyset$ or $O=V(K)$.

Let $p,q\in V(K)$. Let $u\in D_p$, $v\in D_q$, $i\in L(u)\setminus L(v)$ and $j\in L(v)\setminus L(u)$. We prove that
\begin{equation}\label{adj-l}
 u\sim v\quad\text{if and only if}\quad ij\in E(J).
\end{equation}
Clearly neither $L(u)$ nor $L(v)$ is $V(J)$. Thus $p,q\in E\cup O$.
If $p=q\in E$, then~\eqref{adj-l} follows by induction. If $p\ne q$ and $p\in E$, then $pq\in E(K)$ by Claim~\ref{EO}. Hence $u\sim v$. Since $i\in V(J_p)$ and $j\notin V(J_p)$, $ij\in E(J)$. The case $p\ne q$ and $q\in E$ follows by symmetry.

We may suppose $p,q\in O$. Since $L(u),L(v)\subseteq V(J_O)$ and neither contains the other,  we have that neither equals $V(J_O)$. Thus $F\ne\emptyset$, $p,q\in F$, $p\ne q$, $i=\ell_p$ and $j=\ell_q$. By the choice of $K$ and the definition of $J_O$, $u\sim v$ if and only if $pq\in E(K)$, and hence if and only if $ij\in E(J)$. This proves~\eqref{adj-l}.

If $O\ne\emptyset$ and $F\ne\emptyset$, then by~\eqref{familybound}, $\chi(J_O)\le |F|\le(m+1)\omega(D_O)$. This bound also holds if $O=\emptyset$ or if $O\ne\emptyset$ and $F=\emptyset$, since then $\chi(J_O)=0$ or $1$, respectively.
By Claim~\ref{EO}, $E$ is a clique complete to $O$. Hence the union of a maximum clique in $D_O$ and a maximum clique in each $D_p$ with $p\in E$ is a clique of $D$. By induction,
\[
 \chi(J)=\chi(J_O)+\sum_{p\in E}\chi(J_p)
 \le(m+1)\Big(\omega(D_O)+\sum_{p\in E}\omega(D_p)\Big)
 \le(m+1)\omega(D).
\]
This completes the induction on $|V(D)|$. 

For each $y\in Y'$, let $D(y)=\{u\in V(D):N_X(u)\subseteq N_X(y)\}$ and let $R(y)=\bigcup_{u\in D(y)}L(u)$.
Clearly for each $y\in Y'$, $D(y)\ne\emptyset$, and so $R(y)\ne\emptyset$. For $i\in R(y)$ choose $u\in D(y)$ with $i\in L(u)$, and then $Q_i\subseteq N_X(u)\subseteq N_X(y)$.

Let $y,z\in Y'$, $i\in R(y)\setminus R(z)$ and $j\in R(z)\setminus R(y)$. Choose $u\in D(y)$ and $v\in D(z)$ such that $i\in L(u)$ and $j\in L(v)$. Clearly $i\notin L(v)$ and $j\notin L(u)$. Thus $uv\in E(G)$ if and only if $ij\in E(J)$ by (\ref{adj-l}). If $N_X(u)\subseteq N_X(z)$, then $u\in D(z)$, so $i\in R(z)$, a contradiction. Similarly $N_X(v)\nsubseteq N_X(y)$. Choose $x\in N_X(u)\setminus N_X(z)$ and $x'\in N_X(v)\setminus N_X(y)$. Since $N_X(u)\subseteq N_X(y)$ and $N_X(v)\subseteq N_X(z)$, we have $ y,u\in N_Y(x)\setminus N_Y(x')$ and $z,v\in N_Y(x')\setminus N_Y(x)$. By Lemma~\ref{obs:opposite}, $N_Y(x)\setminus N_Y(x')$ is either complete or anticomplete to
$N_Y(x')\setminus N_Y(x)$. So $yz\in E(G)$ if and only if $uv\in E(G)$, and hence if and only if $ij\in E(J)$. Finally, $\chi(J)\le(m+1)\omega(D)\le(m+1)k$ since $V(D)\subseteq Y$. This proves the lemma.
\end{proof}

\medskip

Set $\phi(0)=0$, $\phi(1)=1$, $\phi(2)=2$, $\phi(3)=4$. For $k\ge4$, let
$$
\phi(k)=\phi(k-1)+4k^2\phi(\lfloor k/2\rfloor).
$$
This sequence is nondecreasing.

\begin{lemma}\label{fib}
Let $G$ be an odd-hole-free graph and let $(A,B)$ be an even-path covering pair in $G$. Let $k$ be a positive integer with $\omega(A)\le k$. Then $\nu(A,B)\le \phi(k)$.
\end{lemma}

\begin{proof}
We prove the lemma by induction on $k$. By Observation~\ref{obs:indices}(iv), $\nu(A,B)\le\chi(A)$. If $k=1$, $A$ is stable. If $k=2$, $G[A]$ is bipartite. If $k=3$, then $\chi(A)\le4$ by Lemma~\ref{T-1}. Thus the lemma holds for $k\le3$.

Suppose $k\ge4$ and the lemma holds for all smaller positive integers. Let $q=\lfloor k/2\rfloor$. We may suppose $B\ne\emptyset$. Let $M$ consist of the vertices of $B$ having neighbors in at least two components of $G[A]$. We first prove that $\nu(A,M)\le1$.
Let $Q$ be a nonempty clique in $M$ and choose $a\in A$ with $|N_Q(a)|$ maximum. If $b\in Q\setminus N_Q(a)$, then $b$ has a neighbor $a'$ in a component of $G[A]$ not containing $a$ since $A$ covers $B$. Since $a\not\sim a'$ and $b\in N_Q(a')\setminus N_Q(a)$, Observation~\ref{obs:indices}(iii) gives $N_Q(a)\subsetneq N_Q(a')$, a contradiction. Thus $a$ is complete to $Q$. This implies $\nu(A,M)\le1$.

For each component $F$ of $G[A]$, let $B_F=\{b\in B\setminus M:N_A(b)\cap V(F)\ne\emptyset\}$. If $b\in B_F$ and $c\in B_{F'}$ with $F\ne F'$, choose $x\in N_A(b)$ and $y\in N_A(c)$, and then $x\not\sim y$, $x\not\sim c$ and $y\not\sim b$. If $b\sim c$, then $xbcy$ is an induced path of odd length, contrary to the definition of $(A,B)$. Thus the sets $B_F$ are pairwise anticomplete, and $(B_F:{\mbox{$F$ is a component of $G[A]$}})$ is a partition of $B\setminus M$. By Observation~\ref{obs:indices}(ii), it suffices to prove $\nu(A,B_F)\le \phi(k)-1$ for each component $F$ of $G[A]$.

Fix a component $F$ of $G[A]$ and a vertex $x_0\in V(F)$. For each integer $j\ge0$, let $ X_j=\{x\in V(F):d_F(x_0,x)=j\}$ and $B_j=\{b\in B_F:\min\{i\ge0:N_{X_i}(b)\ne\emptyset\}=j\}$.
 Clearly $\nu(A,B_0)\le1$ since $x_0$ is complete to $B_0$.
Suppose $0\le j<t$, $b\in B_j$, $c\in B_t$, and $b\sim c$; we have
\begin{equation}\label{cross}
 \mbox{if $y\in N_{X_t}(c)\setminus N_{X_t}(b)$
 	then $t=j+1$ and $y$ is complete to $N_{X_j}(b)$.}
\end{equation}
Indeed, let $x\in N_{X_j}(b)$. Since $x\not\sim c$ and $y\not\sim b$, if $x\not\sim y$, then $xbcy$ is an induced path of odd length. Thus $x\sim y$. So (\ref{cross}) holds.

\begin{claim}\label{merge}
Let $r$ be a positive integer. For each $j\ge1$, let $S_j\subseteq B_j$.
If $\nu(X_j,S_j)\le r$ for each $j\ge1$, then $\nu\Big(A,\bigcup_{j\ge1} S_j\Big)\le2r$.
\end{claim}
\begin{proof}
For each $j\ge1$, since $\nu(X_j,S_j)\le r$, suppose $S_j=\bigcup_{i=1}^r S_{j,i}$
so that for each $1\le i\le r$ and each nonempty clique $Q\subseteq S_{j,i}$, there is some $y\in X_j$ that is complete to $Q$. 

Fix $l\in\{1,\ldots,r\}$ and take the union of the sets $S_{j,l}$ over all even $j\ge1$. Let $Q$ be a nonempty clique in this union and let $t$ be the largest integer with $Q\cap S_{t,l}\ne\emptyset$. Choose $y\in X_t$ complete to $Q\cap S_{t,l}$. For $b\in Q\cap S_{j,l}$ with $j<t$, we have $t\ge j+2$. Taking $c\in Q\cap S_{t,l}$ in~\eqref{cross} gives $y\sim b$. Thus $y$ is complete to $Q$. The same holds for odd $j$, proving the claim.
\end{proof}

Suppose $j\ge1$ with $B_j\ne\emptyset$, and let $Z$ be the vertex set of a component of $G[B_j]$. Let $V=N_{X_j}(Z)$. By the definition of $B_j$, $V$ covers $Z$ and $Z$ is anticomplete to $X_0\cup\cdots\cup X_{j-1}$. Since $V\subseteq A$ and $Z\subseteq B$, $(V,Z)$ is an even-path covering pair. Thus $(X_0,\ldots,X_{j-1},V,Z)$ is a good levelling.

Choose $X'$ inclusion-minimal in $X_{j-1}$ covering $V$. By Lemma~\ref{rep}, the graph $J$ on $X'$ is isomorphic to the subgraph induced by the vertices $y_x\in V$ with $N_{X'}(y_x)=\{x\}$, where $x\in X'$, chosen in Lemma~\ref{rep}. Since $V\subseteq A$, $\omega(J)\le k$. Also $\chi(J)=\omega(J)$ by  Lemma~\ref{rep}. For $y\in V$ let $R(y)=N_{X'}(y)$. By Lemma~\ref{rep}, for $y,z\in V$, $i\in R(y)\setminus R(z)$ and $i'\in R(z)\setminus R(y)$, $y\sim z$ if and only if $ii'\in E(J)$. By Lemma~\ref{choice} with $s=k$, there exists $U\subseteq V$ such that for every nonempty clique in $U$, there is a vertex in $X'$ complete to the clique, and $V\setminus U=\bigcup_{i=1}^k V_i$ with $\omega(V_i)\le q$ for $1\le i\le k$. It is certain that 
\begin{equation}\label{e-12}
	 \omega(U)\le k-1.
\end{equation}

Let $a=q+1$ and $W=\{y\in V:\omega(N_{X_{j-1}}(y))\ge a\}$.

\begin{claim}\label{C-high}
For $1\le i\le k^2+1$, there is $W_i$ with $\omega(W_i)\le q$. Moreover $W=\bigcup_{i=1}^{k^2+1}W_i$.
\end{claim}
\begin{proof}
Since $\omega(X_{j-1}\cup V)\le k$, we may apply Lemma~\ref{rep-general} to $W$ with $m=a$. Thus there is a graph $J^*$ with $\chi(J^*)\le(a+1)k$ and for each $i\in V(J^*)$ there is an $a$-clique $Q_i$ in $X_{j-1}$. For each $y\in W$ there is a nonempty set $R^*(y)\subseteq V(J^*)$ such that $Q_i\subseteq N_{X_{j-1}}(y)$ whenever $i\in R^*(y)$. Moreover, for $y,z\in W$, $i\in R^*(y)\setminus R^*(z)$ and $i'\in R^*(z)\setminus R^*(y)$, $y\sim z$ if and only if $ii'\in E(J^*)$.

Let $s=(a+1)k$. Since $k\ge4$, $s=(a+1)k\le k^2$. By Lemma~\ref{choice}, there exists $W^*\subseteq W$ such that $W\setminus W^*=\bigcup_{i=1}^s W_i$ with $\omega(W_i)\le q$ for $1\le i\le s$, and for each nonempty clique $P$ in $W^*$ there is an $i\in\bigcap_{y\in P}R^*(y)$. For such $P$ and $i$, $P\cup Q_i$ is a clique in $A$. Thus $|P|+a\le k$ and so $\omega(W^*)\le k-a\le q$. This proves the claim.
\end{proof}

For $j\ge1$, let $\mathcal Z_j$ be the family of vertex sets of the components of $G[B_j]$. For each $Z\in\mathcal Z_j$, take $V,U,W$ as above and let $S_Z=N_Z(W\cup(V\setminus U))$. By Claim~\ref{C-high} and the choice of $U$, we may write
\[
 W\cup(V\setminus U)=\bigcup_{i=1}^{d}P_i,\qquad d=k^2+k+1,\qquad \omega(P_i)\le q\quad(1\le i\le d).
\]
Since $(P_i,N_Z(P_i))$ is an even-path covering pair and $P_i\subseteq X_j$, induction gives
$\nu(X_j,N_Z(P_i))\le\nu(P_i,N_Z(P_i))\le \phi(q)$.
As $S_Z=\bigcup_{i=1}^d N_Z(P_i)$, we have $\nu(X_j,S_Z)\le d \phi(q)$ by Observation~\ref{obs:indices}(ii).
Let $S_j=\bigcup_{Z\in\mathcal Z_j}S_Z$. If $B_j=\emptyset$, then $S_j=\emptyset$.
Since distinct components are anticomplete, Observation~\ref{obs:indices}(ii) gives $\nu(X_j,S_j)\le d \phi(q)$. By Claim~\ref{merge},
\begin{equation}\label{e-1}
	\nu\Big(A,\bigcup_{j\ge1}S_j\Big)\le2(k^2+k+1)\phi(q).
\end{equation} 
For $j\ge1$ let $L_j=B_j\setminus S_j$. For $b\in L_j\cap Z$, where $Z\in\mathcal Z_j$, we have $\emptyset\ne N_{X_j}(b)\subseteq U\setminus W$. For $j\geq1$, let $ E_j=\{b\in L_j:\text{there exist }c\in L_{j+1}\text{ and }y\in N_{X_{j+1}}(c)
\text{ with }b\sim c,\ b\not\sim y\}$.

\begin{claim}\label{C-maximum}
For each $j\ge1$, $\nu(X_j,E_j)\le(k+3)\phi(q)$.
\end{claim}
\begin{proof}
We may suppose $E_j\ne\emptyset$. Let $X=X_j$, $Y=X_{j+1}$, $B^0=E_j$ and $Z^0=L_{j+1}$. For $b\in B^0$, choose $z\in Z^0$ and $p\in N_Y(z)$ such that $b\sim z$ and $b\not\sim p$. Since $z\in L_{j+1}$, we have $\omega(N_X(p))\le q$ by the definition of $W$ at level $j+1$. By (\ref{cross}), we have
\begin{equation}\label{forced}
 N_X(b)\subseteq N_X(p).
\end{equation}

Let $D$ be the vertex set of a component of $G[B^0]$. Choose a maximum clique $Q$ in $N_X(D)$. Since $|Q|\le k\le3q$, write $Q=Q_1\cup Q_2\cup Q_3$ with $Q_1,Q_2,Q_3$ pairwise disjoint and $|Q_i|\le q$ for $1\le i\le3$. By induction, $\nu(Q_i,N_D(Q_i))\le \phi(q)$ for each $i$. Thus $\nu(X,N_D(Q))\le3\phi(q)$.

Let $C$ be the vertex set of a component of $G[D\setminus N_D(Q)]$ and let $V'=N_X(C)$. For each $r\in Q$ let $M_r=V'\setminus N_X(r)$. We prove that
\begin{equation}\label{missing-bound}
 \omega(M_r)\le q\quad\text{for each }r\in Q.
\end{equation}
Let $r\in Q$. Let $C_r$ be the vertex set of the component of $G[D\setminus N_D(r)]$ containing $C$. Since $G[D]$ is connected and $N_D(r)\ne\emptyset$, some $b_0\in N_D(r)$ has a neighbor in $C_r$. Choose $z\in Z^0$ and $p\in N_Y(z)$ with $b_0\sim z$ and $b_0\not\sim p$. By~\eqref{forced}, $p\sim r$.

Suppose $x\in M_r\setminus N_X(p)$. Since $N_X(b_0)\subseteq N_X(p)$ and $X$ is anticomplete to $Z^0$, $x\not\sim b_0$ and $x\not\sim z$. Also $x\not\sim r$ and $x\ne r$ since $Q$ is anticomplete to $C$. Since $x$ has a neighbor in $C\subseteq C_r$, there is a shortest $px$-path $P$ in $G[C_r\cup\{p,z,b_0,x\}]$. As $(A,B)$ is an even-path covering pair, $P$ has even length.

If $b_0\in V(P)$, then the subpath of $P$ from $p$ to $b_0$ has length two since $p\not\sim b_0$, $p\sim z$ and $z \sim b_0$. We may replace this subpath by $pzb_0$, since the resulting path is still shortest. Replacing $pzb_0$ by $rb_0$ now gives an induced odd $rx$-path with interior in $D$, since $r$ is anticomplete to $C_r\cup\{x\}$. This is a contradiction.

Thus $b_0\notin V(P)$. Since $r$ is anticomplete to $C_r\cup\{z,x\}$, adding $rp$ to $P$ gives an induced odd $rx$-path, say $P^1$. Let $R=X_0\cup\cdots\cup X_{j-1}$. Since $G[R]$ is connected and $R$ covers $X$, there is an induced $rx$-path through $R$, say $P^2$. There is also an induced $rx$-path through $D$, say $P^3$ since $r,x\in N_X(D)$ and $G[D]$ is connected. Since $(A,B)$ is an even-path covering pair, $P^3$ has even length. Since $R$ is anticomplete to $D$, $P^2$ has even length by Observation~\ref{obs:paths}. But $R$ is also anticomplete to $\{p,z\}$, so $P^1$ and $P^2$ can form an odd hole, a contradiction.
Thus $M_r\subseteq N_X(p)$, proving~\eqref{missing-bound}.

Since $V'\cap Q=\emptyset$ and $Q$ is a maximum clique in $N_X(D)$, every $x\in V'$ is nonadjacent to some $r\in Q$. Hence $V'=\bigcup_{r\in Q}M_r$. By~\eqref{missing-bound} and induction, $\nu(M_r,N_C(M_r))\le \phi(q)$ for each $r\in Q$. Since $V'$ covers $C$, $\nu(X,C)\le |Q|\phi(q)\le k\phi(q)$. Distinct such components are anticomplete. Including $N_D(Q)$, we obtain $\nu(X,D)\le(k+3)\phi(q)$. Since distinct components of $G[B^0]$ are anticomplete, the claim follows.
\end{proof}

By Claims~\ref{merge} and~\ref{C-maximum}, $\nu(A,\bigcup_{j\ge1}E_j)\le2(k+3)\phi(q)$. We finally prove that
\begin{equation}\label{last-merge}
 \nu\Big(A,\bigcup_{j\ge1}(L_j\setminus E_j)\Big)\le \phi(k-1).
\end{equation}
Let $r=\phi(k-1)$. For $j\ge1$ and $Z\in\mathcal Z_j$, let $Z'=Z\cap(L_j\setminus E_j)$. Since $U\subseteq X_j$ covers $Z'$ and $\omega(U)\le k-1$ by (\ref{e-12}), induction gives $\nu(X_j,Z')\le\nu(U,Z')\le r$.
Distinct components of $G[B_j]$ are anticomplete, so $\nu(X_j,L_j\setminus E_j)\le r$ by Observation~\ref{obs:indices}(ii). Thus we may write $ L_j\setminus E_j=\bigcup_{i=1}^r T_{j,i}$
with $T_{j,1},\ldots,T_{j,r}$ pairwise disjoint, so that every nonempty clique in each $T_{j,i}$ has a common neighbor in $X_j$.

For $1\le i\le r$, let $T_i=\bigcup_{j\ge1}T_{j,i}$. Then $\bigcup_{j\ge1}(L_j\setminus E_j)=\bigcup_{i=1}^r T_i$ and $T_1,\ldots,T_r$ are pairwise disjoint.
Let $Q$ be a nonempty clique in $T_i$, let $t=\max\{j:Q\cap L_j\ne\emptyset\}$ and choose $y\in X_t$ complete to $Q\cap L_t=Q\cap T_{t,i}$. Let $c\in Q\cap L_t$. If $b\in Q\cap L_j$ with $j<t$ and $b\not\sim y$, then $j=t-1$ by~\eqref{cross}. Since $c\in L_{j+1}$, $b\sim c$ and $c\sim y$, we have $b\in E_j$, a contradiction. Thus $y$ is complete to $Q$. This proves~\eqref{last-merge}.

Recall that $\nu(A,B_0)\leq1$. By Observation~\ref{obs:indices}(ii) and (\ref{e-1}), we obtain $\nu(A,B_F)\le 1+2(k^2+k+1)\phi(q)+2(k+3)\phi(q)+\phi(k-1)\le \phi(k)-1$. This completes the induction.
\end{proof}

Let $\omega\ge4$ and $n\ge1$ be integers. Let $G$ be an odd-hole-free graph with $\omega(G)\le\omega$ such that $\chi(S)\le n$ for every $S\subseteq V(G)$ with $\omega(S)<\omega$. We keep $\omega$, $n$ and $G$ fixed throughout the rest of the proof until Lemma~\ref{onestep}.

Let $J$ be any graph and let $U$ be a nonempty subset of $V(J)$. There is a partition of $U$ into sets each of which induces a subgraph of $J$ with clique number less than $\omega$. Let $\mu(U)$ be the minimum number of parts in such a partition, and let $\mu(\emptyset)=0$.

 Clearly, for every $U\subseteq V(G)$, we have $\chi(U)\le n\mu(U)$.  If $U=U_1\cup\cdots\cup U_r\subseteq V(G)$, then $\mu(U)\le\sum_{i=1}^r\mu(U_i)$.  If the sets are pairwise anticomplete, then $\mu(U)=\max_i\mu(U_i)$. 

\begin{lemma}\label{evenbound}
If $(A,B)$ is an even-path covering pair in $G$ and $\omega(A)\le k$, where $k\ge1$ is an integer,
then $\mu(B)\le \phi(k)$.
\end{lemma}
\begin{proof}
We may suppose $B\ne\emptyset$. By Lemma~\ref{fib}, there is a partition $B=\bigcup_{i=1}^r B_i$ with $r\le \phi(k)$ such that for each $i$ and for every nonempty clique $Q$ in $B_i$, there is a vertex in $A$ complete to $Q$. So for $1\le i\le r$, $\omega(B_i)+1\le\omega(G)\le\omega$, and hence $\mu(B)\le r\le \phi(k)$.
\end{proof}

The following result is attributed to Bruce Reed in the proof of~\cite[4.3]{SS}.

\begin{lemma}\label{reed}
Let $\lev$ be a levelling in an odd-hole-free graph $J$ with $d\ge2$. Write $X=L_{d-2}$,
$A=L_{d-1}$ and $B=L_d$. Suppose that $J[B]$ is connected, $B$ covers $A$, $X$ is inclusion-minimal in $X$ 
covering $A$, and the parent rule holds
at $X$. Then $J[X]$ is a cograph.
\end{lemma}

\begin{proof}
If $d=2$, then $|X|=1$ and the lemma holds. Suppose $d\ge3$ and let $x_1x_2x_3x_4$ be an induced $P_4$ in $J[X]$. Choose a parent $s$ of $x_1$. By the parent rule at $X$, $s$ is complete to $\{x_1,x_2,x_3,x_4\}$.
For $j\in\{1,4\}$, since $X\setminus\{x_j\}$ does not cover $A$, there exists $a_j\in A$ with $N_X(a_j)=\{x_j\}$. Clearly $a_1\ne a_4$. Since $J[B]$ is connected and $B$ covers $\{a_1,a_4\}$, there is a shortest $a_1a_4$-path $P$ in $J[B\cup\{a_1,a_4\}]$.

Let $P'$ be obtained from $P$ by adding $x_1a_1$ and $a_4x_4$. Since $X$ is anticomplete to $B$ and $N_X(a_j)=\{x_j\}$ for $j=1,4$, $P'$ is induced and its interior is anticomplete to $\{x_2,x_3\}$. Also $s$ is anticomplete to $A\cup B$.  But then one of $x_1a_1P'a_4x_4x_3x_2x_1$ and $sx_1a_1P'a_4x_4s$ is an odd hole.
\end{proof}

\begin{lemma}\label{support}
Let $\lev$ be a levelling with $d\ge2$ in an odd-hole-free graph $J$, with $X=L_{d-2}$, $A=L_{d-1}$ and $B=L_d$. Suppose that the parent rule holds at $L_i$ for $0\le i\le d-2$, $J[B]$ is connected,  $B$ covers $A$, and  $X$ is an inclusion-minimal set covering $A$.
There is a cograph $H$ on $X$ with the following properties.
\begin{itemize}
\item For each $a\in A$, $N_X(a)$ is a homogeneous set of $H$ and $H[N_X(a)]=J[N_X(a)]$.
\item If a path between distinct $x,x'\in X$ has interior in
$A\cup B$, length at least three, and no possible chord other than
$xx'$, then its length is odd if and only if $xx'\in E(H)$.
\item For nonadjacent $a,b\in A$, all floor-$ab$-paths have the same parity. This parity is even if
$N_X(a)\cap N_X(b)\ne\emptyset$.
\item For $a,b\in A$ with incomparable sets $N_X(a),N_X(b)$, take the
edge $ab$ if $a\sim b$, and otherwise any induced path between them
with interior in $B$. Its length is odd if and only if $N_X(a)\setminus N_X(b)$ is complete to
$N_X(b)\setminus N_X(a)$ in $H$.
\end{itemize}
\end{lemma}

\begin{proof}
 Let $H$ be the graph obtained from $J[X]$ by adding an edge between each pair of nonadjacent vertices $x,x'$ for which there is an odd ceiling-$xx'$-path.

Let $x,x'\in X$ be distinct and nonadjacent in $J$. Since $J[B]$ is connected and $B$ covers $A$, $J[A\cup B]$ is connected. Thus there is a floor-$xx'$-path. By Observation~\ref{obs:paths}, there is a ceiling-$xx'$-path. We have
\begin{equation}\label{upper-par}
 \text{all ceiling-}xx'\text{-paths and floor-}xx'\text{-paths have the same parity.}
\end{equation}
Let $P$ be a path as in the second assertion. If $x\not\sim x'$, then $P$ is a floor-$xx'$-path, so the assertion follows from~\eqref{upper-par} and the definition of $H$. If $x\sim x'$, then $xx'\in E(H)$. If $P$ has even length, then its length is at least four, and $P$ together with $xx'$ forms an odd hole. Thus $P$ has odd length. This proves the second assertion.

\begin{claim}\label{C-cograph}
The graph $H$ is a cograph.
\end{claim}
\begin{proof}
We may suppose $d\ge3$. Let $C$ be the vertex set of a component of $J[X]$. By the parent rule, all vertices of $C$ have the same nonempty set of parents. If $x,x'\in C$ are nonadjacent, then a common parent gives a ceiling-$xx'$-path of length two. By~\eqref{upper-par}, $xx'\notin E(H)$. Thus $H[C]=J[C]$.

Let $z\in X\setminus C$ and $x,x'\in C$. Since $x,x'$ have the same neighbors in $L_0\cup\cdots\cup L_{d-3}$ and  $\{x,x'\}$ is anticomplete to $z$, replacing $x$ by $x'$ in a ceiling-$xz$-path gives a ceiling-$x'z$-path of the same length. Hence $xz\in E(H)$ if and only if $x'z\in E(H)$. Thus $C$ is a homogeneous set of $H$.

Choose a set $R$ containing exactly one vertex of each component of $J[X]$. Then $R$ is stable in $J$. By~\eqref{upper-par} and the parent rule at $L_1,\ldots,L_{d-3}$, we may apply Lemma~\ref{sspar} to $(L_0,\ldots,L_{d-3},R)$. Thus $H[R]$ is a cograph.

Suppose that $H$ contains an induced $P_4$ with vertex set $S$. By Lemma~\ref{reed}, $J[X]$ is a cograph. Since $H[C]=J[C]$ for each component $C$ of $J[X]$, $S$ meets at least two components. If there is a component $C$ of $J[X]$ with $2\le|S\cap C|\le3$, then $S\cap C$ is a proper homogeneous set of $H[S]$, which is impossible for a $P_4$. Thus $S$ meets four distinct components. This implies there is an induced $P_4$ in $H[R]$, a contradiction.
\end{proof}

For each $x\in X$, since $X\setminus\{x\}$ does not cover $A$, choose $a_x\in A$ with $N_X(a_x)=\{x\}$.
Let $a\in A$. If $x,x'\in N_X(a)$ are nonadjacent, then $xax'$ is a floor-$xx'$-path of length two. By~\eqref{upper-par}, $xx'\notin E(H)$. Since $H$ contains every edge of $J[X]$, $H[N_X(a)]=J[N_X(a)]$.

Let $z\in X\setminus N_X(a)$. Let $P$ be a shortest $aa_z$-path in $J[B\cup\{a,a_z\}]$. For every $x\in N_X(a)$, add $xa$ and $a_zz$ to $P$. Since $N_X(a_z)=\{z\}$, $z\not\sim a$ and $X$ is anticomplete to $B$, the only possible chord is $xz$. By the second assertion, $xz\in E(H)$ if and only if $xaPa_zz$ has odd length. Since $P$ is fixed, $z$ is complete or anticomplete to $N_X(a)$ in $H$. This proves the first assertion.

Let $a,b\in A$ with $N_X(a),N_X(b)$ incomparable. Let $P$ be the edge $ab$ if $a\sim b$, and any floor-$ab$-path otherwise. Choose any $x\in N_X(a)\setminus N_X(b)$ and $z\in N_X(b)\setminus N_X(a)$. Since $x\not\sim b$, $z\not\sim a$ and $X$ is anticomplete to $B$, adding $xa$ and $bz$ to $P$ gives a path whose only possible chord is $xz$. By the second assertion, $xz\in E(H)$ if and only if $P$ has odd length. Since $x,z$ are arbitrary, the last assertion follows.

Finally suppose $a\not\sim b$. If $x\in N_X(a)\cap N_X(b)$, then $axb$ has length two and $x$ is anticomplete to $B$. Thus every floor-$ab$-path is even by Observation~\ref{obs:paths}. Otherwise $N_X(a)$ and $N_X(b)$ are disjoint and hence incomparable. By the last assertion all floor-$ab$-paths have the same parity.
\end{proof}

\medskip

For any levelling in $G$ as in Lemma~\ref{support}, let $H$ denote the graph constructed in Lemma~\ref{support}.  For $A,X\subseteq V(G)$ and $U\subseteq A$, let $D_0(U)$ be the graph on $U$ consisting of the edges $ab$ of $G[U]$ for which $N_X(a),N_X(b)$ are incomparable.

\begin{lemma}\label{front}
Let $\lev$ be a levelling in $G$ of depth $d\ge2$ with last three levels $X,A,B$, in this order. Suppose that the parent rule holds at $L_i$ for $0\le i\le d-2$, that $G[B]$ is connected, that $B$ covers $A$, and that $X$ is an inclusion-minimal set covering  $A$. Let $b(\omega)$ be a number such that, for every $U\subs A$,
$\mu(N_B(U))\leq b(\omega)$ whenever each component of $D_0(U)$ has
a common neighbor in $B$. Then $\mu(B)\leq 1+3\phi(\omega-1)+2b(\omega)$.
\end{lemma}

\begin{proof}
We may assume that $X\ne\emptyset$. Fix $x_0\in X$. Since $X$ is inclusion-minimal in $X$ covering $A$, choose $a_0\in A$ with $N_X(a_0)=\{x_0\}$. Since $\omega(N_B(a_0))\le\omega-1$, $\mu(N_B(a_0))\le1$.
We may suppose $B\ne N_B(a_0)$. Let $C$ be the vertex set of a component of $G[B\setminus N_B(a_0)]$. Since $G[B]$ is connected and $N_B(a_0)\ne\emptyset$, there is $t\in N_B(a_0)$ that has a neighbor in $C$.

We first prove that $\mu(N_C(N_A(w)))\le \phi(\omega-1)$ for each $w\in\{x_0,a_0,t\}$. Let $w$ be such a vertex and let $T=N_A(w)$. For nonadjacent $a,b\in T$ and for each induced $ab$-path $P$ through $N_C(T)$, if $w=x_0$ or $w=a_0$, then $w$ is anticomplete to $C$, and thus $P$ has the same parity as $awb$ by Observation~\ref{obs:paths}; if $w=t$, both $atb$ and $P$ are floor-$ab$-paths and hence have the same parity by Lemma~\ref{support}. In either case $P$ has even length. Thus $(T,N_C(T))$ is an even-path covering pair. Since $w$ is complete to $T$, $\omega(T)\le\omega-1$. By Lemma~\ref{evenbound}, $\mu(N_C(T))\le \phi(\omega-1)$.

Let $U=N_A(C)\setminus(N_A(x_0)\cup N_A(a_0)\cup N_A(t))$. For each $a\in U$, $x_0\notin N_X(a)$. By Lemma~\ref{support}, for each $a\in U$, $N_X(a)$ is a homogeneous set of $H$. Let $U_1$ consist of the vertices $a\in U$ for which $x_0$ is complete to $N_X(a)$ in $H$, and let $U_2=U\setminus U_1$. Then $x_0$ is anticomplete to $N_X(a)$ in $H$ for every $a\in U_2$. Let $U'\in\{U_1,U_2\}$.

\begin{claim}\label{C-pathneighbor}
For every edge $ab$ of $D_0(U')$, each induced path from $t$ to $a$ through $C$ has an internal vertex adjacent to $b$.
\end{claim}
\begin{proof}
Let $ab\in E(D_0(U'))$. Since $a\not\sim t$ and $C$ covers $\{a,t\}$, there exists an induced $ta$-path through $C$. Let $P$ be any such path. Since $N_X(a)$ and $N_X(b)$ are incomparable, choose $x\in N_X(a)\setminus N_X(b)$ and $x'\in N_X(b)\setminus N_X(a)$.

Suppose that $b$ has no neighbor in the interior of $P$. Add $x_0a_0$ and $a_0t$ at the beginning of $P$. At the other end add $ax$ to obtain a path $P^1$, or add $ab$ and $bx'$ to obtain a path $P^2$. Since $a,b\in U$, $\{a,b\}$ is anticomplete to $\{x_0,a_0,t\}$. Also $a_0$ is anticomplete to $C$, $N_X(a_0)=\{x_0\}$, $x'\not\sim a$ and $X$ is anticomplete to $B$. Thus the only possible chords of $P^1,P^2$ are $x_0x,x_0x'$, respectively. By the choice of $U'$, $x_0x\in E(H)$ if and only if $x_0x'\in E(H)$. By Lemma~\ref{support}, $P^1$ and $P^2$ have the same parity, a contradiction.
\end{proof}

\begin{claim}\label{C-common}
Every component of $D_0(U')$ has a common neighbor in $C$.
\end{claim}
\begin{proof}
For $a\in U'$ let $R_a$ be the vertex set of the component containing $t$ in $G[(C\cup\{t\})\setminus N_G(a)]$; this is well defined since $a\not\sim t$. Let $ab\in E(D_0(U'))$. We prove that $R_a=R_b$. Suppose $b$ has a neighbor in $R_a$. A shortest $tb$-path in $G[R_a\cup\{b\}]$ is induced and has all its internal vertices in $C\setminus N_C(a)$. This contradicts Claim~\ref{C-pathneighbor} applied to $b,a$. Thus $b$ is anticomplete to $R_a$. Since $G[R_a]$ is connected and $t\in R_a$, $R_a\subseteq R_b$. By symmetry $R_b\subseteq R_a$, so $R_a=R_b$.

Let $S$ be the vertex set of a component of $D_0(U')$. Since $R_a=R_b$ for each edge $ab$ of $D_0(U')$, we have $R_a=R$ for all $a\in S$, where $R$ is a fixed set. Since $C$ covers $S$, $R\ne C\cup\{t\}$. Since $G[C\cup\{t\}]$ is connected, choose $v\in C\setminus R$ with a neighbor in $R$.  Now $v$ is complete to $S$.
\end{proof}

By Claim~\ref{C-common} and the hypothesis, $\mu(N_B(U_i))\le b(\omega)$ for $i=1,2$. By the definition of $U$, $N_A(C)\subseteq U_1\cup U_2\cup N_A(x_0)\cup N_A(a_0)\cup N_A(t)$. Since $A$ covers $C$, this union covers $C$. Thus $\mu(C)\le3\phi(\omega-1)+2b(\omega)$ by the bounds on $\mu(N_C(N_A(w)))$ for $w\in\{x_0,a_0,t\}$. Since distinct components of $G[B\setminus N_B(a_0)]$ are anticomplete and $\mu(N_B(a_0))\le1$, we have $\mu(B)\le1+3\phi(\omega-1)+2b(\omega)$.
\end{proof}

In a rooted tree, a node $s$ is an \emph{ancestor} of a node $t$ if $s$ lies on the path from the root to $t$. We then call $t$ a \emph{descendant} of $s$. The relation is proper if $s\ne t$. The \emph{lowest common ancestor} of a nonempty set of nodes is their common ancestor farthest from the root.

Let $J$ be a nonempty cograph. By repeatedly applying
Lemma~2.1 to partition a vertex set into two nonempty
sets that are complete or anticomplete to each other
in $J$, until each set is a singleton, we obtain a
rooted binary tree $T$ whose leaves are the vertices
of $J$. For each node $t$ of $T$, let $L(t)$ be the
set of leaves of the subtree of $T$ rooted at $t$.
In particular, if $t$ is a leaf of $T$, then
$L(t)=\{t\}$. For each internal node $t$ of $T$,
fix an order of its two children $t_1$ and $t_2$,
and call them child~1 and child~2 of $t$, respectively.
We have $L(t)=L(t_1)\cup L(t_2)$ and $L(t_1)\cap L(t_2)=\emptyset$.
We call $t$ a join node if $L(t_1)$ is complete to
$L(t_2)$ in $J$, and a union node if $L(t_1)$ is
anticomplete to $L(t_2)$ in $J$. For any two distinct
vertices $u,v\in V(J)$, let $t$ be their lowest
common ancestor in $T$. Then $uv\in E(J)$ if and
only if $t$ is a join node. For a node $t$ of $T$
and a leaf $v$ of $T$, we say that $v$ is below
$t$ if $v\in L(t)$.

\begin{lemma}\label{assembly}
Let $q\ge1$ be an integer. Let $R$ be a graph with $\omega(R)\le\omega$, let $K$ be a cograph, and let $Z\subseteq V(R)$.
Suppose $Z=\bigcup_{p\in V(K)} A_p$, where the sets $A_p$ are pairwise disjoint and $\mu(A_p)\le q$ for each $p\in V(K)$. We call the sets $A_p$ groups. Suppose that the following hold.
\begin{enumerate}
\item[(i)] For distinct $p,t\in V(K)$, an edge between $A_p$ and $A_{t}$ implies $pt\in E(K)$. 
\item[(ii)] If $bcd$ is an induced path with $b\in A_p$, $c\in A_s$ and $d\in A_t$ for distinct $p,s,t$, then $pt\notin E(K)$. 
\end{enumerate}
Then $\mu(Z)\le 2q$.

\end{lemma}

\begin{proof}
If $|V(K)|=0$, then $Z=\emptyset$ and the result follows. Let $T$ be a rooted binary tree for $K$ as above. For each node $t$ of $T$, let $Z(t)=\bigcup_{p\in L(t)}A_p$. We prove by induction on $|L(t)|$ that there is a map $f:Z(t)\to\{1,2\}$ such that
\begin{equation}\label{both}
 f(Q)=\{1,2\}\quad\text{for every }\omega\text{-clique }Q\subseteq Z(t)\text{ meeting at least two groups}.
\end{equation}
If $t$ is a leaf, then $Z(t)=A_t$, so we may take $f$ to be constant. Suppose that $t$ is an internal node with children $t_1,t_2$. For $r=1,2$, let $Z_r=Z(t_r)$. Since $|L(t_r)|<|L(t)|$, induction gives a map $f_r:Z_r\to\{1,2\}$ satisfying~\eqref{both} on $Z_r$.

If $t$ is a union node, then $L(t_1)$ is anticomplete to $L(t_2)$ in $K$. By (i), $Z_1$ is anticomplete to $Z_2$ in $R$. Thus we may let $f=f_r$ on $Z_r$ for $r=1,2$.
Suppose that $t$ is a join node. Then $L(t_1)$ is complete to $L(t_2)$ in $K$. For each $r\in\{1,2\}$ and each $\omega$-clique $Q\subseteq Z_r$, we prove that
\begin{equation}\label{no-cross}
 \mbox{if $Q$ meets at least two groups, then $Q$ is anticomplete to $Z_{3-r}$.}
\end{equation}
Suppose that $Q$ meets at least two groups and choose $x\in Z_{3-r}$ and $y\in Q$ with $xy\in E(R)$. For every $z\in Q$ in a group different from that of $y$, $x\sim z$ by (ii). Let $z$ be one such vertex. Applying the same argument with $z$ in place of $y$ gives $x\sim w$ for each $w\in Q$ in the group of $y$. Thus $Q\cup\{x\}$ is an $(\omega+1)$-clique, proving~\eqref{no-cross}.

For each $r\in\{1,2\}$ and each $v\in Z_r$, let $f(v)=f_r(v)$ if $v$ belongs to an $\omega$-clique in $Z_r$ meeting at least two groups, and let $f(v)=r$ otherwise. An $\omega$-clique contained in $Z_r$ and meeting at least two groups retains both values by induction. If an $\omega$-clique meets both $Z_1,Z_2$, then by~\eqref{no-cross} every vertex in the clique belonging to $Z_r$ has value $r$, where $r\in\{1,2\}$. This proves~\eqref{both}.

At the root $t$ of $T$, we have $L(t)=V(K)$ and hence $Z(t)=Z$. Fix the resulting map $f$ on $Z$. For each $p\in V(K)$, since $\mu(A_p)\le q$, write $A_p=\bigcup_{l=1}^q A_{p,l}$ with $A_{p,1},\ldots,A_{p,q}$ pairwise disjoint and $\omega(A_{p,l})<\omega$ for $1\le l\le q$. For $1\le l\le q$ and $r\in\{1,2\}$, let $Z_{l,r}=\{v\in\bigcup_{p\in V(K)} A_{p,l}:f(v)=r\}$. Then $Z=\bigcup_{l=1}^q(Z_{l,1}\cup Z_{l,2})$ and the sets $Z_{l,r}$ are pairwise disjoint.  If there is an $\omega$-clique in $Z_{l,r}$, then by~\eqref{both}, it lies in a single $A_{p,l}$, a contradiction. Hence $\mu(Z)\le2q$.
\end{proof}

\begin{lemma}\label{bands}
Let $\lev$ be a levelling in $G$ of depth $d\ge2$ with last three levels $X,A,B$, in this order. Suppose that the parent rule holds at $L_i$ for $0\le i\le d-2$, that $G[B]$ is connected, that $B$ covers $A$, and that $X$ is an inclusion-minimal set covering $A$. Let $U\subs A$ be such that every component of $D_0(U)$ has a
common neighbor in $B$. Suppose $m\le\omega(N_X(a))<2m$ for all
$a\in U$, where $1\leq m\leq \omega-1$. Then we can write $U=W_1\cup W_2\cup W_3$ with $W_1,W_2,W_3$ pairwise disjoint so that for each nonempty $W\in\{W_1,W_2,W_3\}$
there exist a cograph $J$ and a map $\lambda:W\to V(J)$ satisfying the following.
\begin{enumerate}
\item[(i)] If $a,b\in W$, $a\not\sim b$ and $\lambda(a)=\lambda(b)$, then every floor-$ab$-path has even length.
\item[(ii)] If $a,b\in W$ and $\lambda(a)\ne\lambda(b)$, then $N_X(a)$ and $N_X(b)$ are incomparable. For every $x\in N_X(a)\setminus N_X(b)$ and $x'\in N_X(b)\setminus N_X(a)$, $xx'\in E(H)$ if and only if $\lambda(a)\lambda(b)\in E(J)$.
\end{enumerate}
\end{lemma}

\begin{proof}
We may suppose $U\ne\emptyset$. Choose a maximal family of pairwise disjoint sets $U_1,\ldots,U_l$ among the inclusion-minimal members of $\{N_X(a):a\in U\}$. For each $p\in\{1,\ldots,l\}$ choose $u_p\in U$ with $N_X(u_p)=U_p$. For each $a\in U$ let $I_a=\{p\in\{1,\ldots,l\}:U_p\subseteq N_X(a)\}$ and $T_a=\{p\in\{1,\ldots,l\}:U_p\cap N_X(a)\ne\emptyset\}$; clearly $I_a\subseteq T_a$. For any $a\in U$, since $N_X(a)$ contains an inclusion-minimal member of $\{N_X(a):a\in U\}$ and each such member meets some $U_p$, where $p\in\{1,\cdots,l\}$, by maximality, $T_a\ne\emptyset$. If $p\in T_a\setminus I_a$, then $U_p\nsubseteq N_X(a)$ and $N_X(a)\nsubseteq U_p$ by minimality of $U_p$.

Let $W_1=\{a\in U:I_a\ne\emptyset\}$. Let $W_2$ consist of all $a\in U\setminus W_1$ such that for every $p\in T_a$, $U_p\setminus N_X(a)$ is anticomplete to $N_X(a)\setminus U_p$ in $H$. Let $W_3=U\setminus(W_1\cup W_2)$.

By Lemma~\ref{support} and Observation~\ref{homfacts}, for $a,b\in A$ with  $N_X(a),N_X(b)$ incomparable, $N_X(a)\setminus N_X(b)$ and $N_X(b)\setminus N_X(a)$ are complete or anticomplete to each other in $H$. Thus to check the equivalence in (ii) it suffices to check it for one pair $x,x'$ with $x\in N_X(a)\setminus N_X(b)$ and $x'\in N_X(b)\setminus N_X(a)$. By Lemma~\ref{support} again, if $a\not\sim b$, then to prove (i) it suffices to find a common neighbor in $X$, or, when $N_X(a)$ and $N_X(b)$ are disjoint, a nonedge of $H$ between them.

Let $J_0$ be the graph on $\{1,\ldots,l\}$ in which $pq$ is an edge if and only if $p\ne q$ and $U_p$ is complete to $U_q$ in $H$. Since the $U_p$, where $p\in\{1,\cdots,l\}$, are disjoint homogeneous sets of $H$,  $J_0$ is isomorphic to an induced subgraph of $H$. Thus $J_0$ is a cograph. For $1\le p\le l$ let $[p]=\{q\in V(J_0):N_{J_0}(q)=N_{J_0}(p)\}$. If $q\in[p]$, then $pq\notin E(J_0)$ since $q\notin N_{J_0}(q)$. For any two distinct $[p],[q]$, they are complete or anticomplete to each other. Let $J$ be the graph on $\{[p]:p\in \{1,\cdots,l\}\}$ in which $[p]$ and $[q]$ are adjacent if and only if $pq\in E(J_0)$. It is certain that $J$ is isomorphic to an induced subgraph of $J_0$, and so $J$ is a cograph. 

\smallskip
\noindent\textit{The set $W_1$.} Let $a\in W_1$. We first prove that $[p]=[q]$ for all $p,q\in I_a$.
If $pq\in E(J_0)$ for some $p,q\in I_a$, then $U_p$ is complete to $U_q$ in $H$, and so the union of an $m$-clique in $U_p$ and an $m$-clique in $U_q$ is a $2m$-clique in $H[N_X(a)]=G[N_X(a)]$ by Lemma~\ref{support}, a contradiction. Thus $I_a$ is stable in $J_0$. For $r\in \{1,\cdots,l\}\setminus I_a$ choose $z\in U_r\setminus N_X(a)$. Since $N_X(a)$ is a homogeneous set of $H$, $z$ is complete or anticomplete to $N_X(a)$ in $H$. Since $U_p\subseteq N_X(a)$ for every $p\in I_a$, $r$ is complete or anticomplete to $I_a$ in $J_0$. Thus for all $p,q\in I_a$, $[p]=[q]$. Let $\lambda(a)=[p]$ for any $p\in I_a$.

Let $a,b\in W_1$ and choose $p\in I_a$, $q\in I_b$. Suppose first that $a\not\sim b$ and $\lambda(a)=\lambda(b)$. We may suppose $N_X(a)\cap N_X(b)=\emptyset$ by Lemma~\ref{support}. Then $p\ne q$ and $[p]=[q]$, so $U_p$ is anticomplete to $U_q$ in $H$ and thus (i) holds by Lemma~\ref{support}.

Suppose $\lambda(a)\ne\lambda(b)$. By the definition of $\lambda$, $p\notin I_b$ and $q\notin I_a$. Choose $x\in U_p\setminus N_X(b)$ and $x'\in U_q\setminus N_X(a)$. Then $x\in N_X(a)\setminus N_X(b)$ and $x'\in N_X(b)\setminus N_X(a)$. Thus $N_X(a)$ and $N_X(b)$ are incomparable. By the definitions of $J_0$ and $J$, $xx'\in E(H)$ if and only if $pq\in E(J_0)$, and hence if and only if $\lambda(a)\lambda(b)\in E(J)$. This proves (ii).

\smallskip
\noindent\textit{The set $W_2$.} Let $a\in W_2$. For each $p\in T_a$, $U_p\cap N_X(a)\ne\emptyset$ and they are incomparable; by the definition of $W_2$ and Observation~\ref{homfacts}, $N_X(a)\setminus U_p$ is anticomplete to $U_p$ in $H$. We prove that $[p]=[q]$ for all $p,q\in T_a$.
For distinct $p,q\in T_a$, choose $x\in U_q\cap N_X(a)$. Since $U_p\cap U_q=\emptyset$, $x\in N_X(a)\setminus U_p$. Thus $x$ is anticomplete to $U_p$ in $H$ and so $pq\notin E(J_0)$. For $r\in \{1,\cdots,l\}\setminus T_a$, $U_r$ and $N_X(a)$ are disjoint homogeneous sets of $H$, hence they are complete or anticomplete to each other. Since $N_X(a)$ meets each $U_p$ with $p\in T_a$, $r$ is complete or anticomplete to $T_a$ in $J_0$. Thus for all $p,q\in T_a$, $[p]=[q]$. Let $\lambda(a)=[p]$ for any $p\in T_a$.

Let $a,b\in W_2$ and choose $p\in T_a$, $q\in T_b$. Suppose $a\not\sim b$ and $\lambda(a)=\lambda(b)$. Then $[p]=[q]$. Again we may suppose $N_X(a)\cap N_X(b)=\emptyset$. If $p\ne q$, then  $U_p$ is anticomplete to $U_q$ in $H$. Choose $x\in N_X(a)\cap U_p$ and $x'\in N_X(b)\cap U_q$. Then $xx'\notin E(H)$. If $p=q$, choose $x\in N_X(a)\setminus U_p$ and $x'\in N_X(b)\cap U_p$. Such an $x$ exists by the incomparability of $N_X(a)$ and $U_p$. Again $xx'\notin E(H)$ since $N_X(a)\setminus U_p$ is anticomplete to $U_p$ in $H$. This proves (i).

Suppose $\lambda(a)\ne\lambda(b)$. By the definition of $\lambda$, $T_a\cap T_b=\emptyset$. Choose $x\in N_X(a)\cap U_p$ and $x'\in N_X(b)\cap U_q$. Since $p\notin T_b$ and $q\notin T_a$, $x\notin N_X(b)$ and $x'\notin N_X(a)$. Thus $N_X(a),N_X(b)$ are incomparable. As for $W_1$, $xx'\in E(H)$ if and only if $pq\in E(J_0)$, and hence if and only if $\lambda(a)\lambda(b)\in E(J)$. This proves (ii).

\smallskip
\noindent\textit{The set $W_3$.} Let $a\in W_3$. Since $a\notin W_1\cup W_2$, there is a $p\in T_a$ such that $U_p\setminus N_X(a)$ and $N_X(a)\setminus U_p$ are not anticomplete in $H$. By Observation~\ref{homfacts}, these two sets and $U_p\cap N_X(a)$ are pairwise complete in $H$. In particular, $H[N_X(a)]$ is connected since $N_X(a)\setminus U_p$ and $U_p\cap N_X(a)$ are nonempty and complete to each other.

If $a\not\sim u_p$, there exists a floor-$au_p$-path since $G[B]$ is connected and $B$ covers $\{a,u_p\}$. By Lemma~\ref{support}, this path is even since $N_X(a)\cap U_p\ne\emptyset$. But then since $N_X(a)\setminus U_p$ is complete to $U_p\setminus N_X(a)$ in $H$, this path has odd length by Lemma~\ref{support} again, a contradiction. Thus $a\sim u_p$ and hence $au_p\in E(D_0(U))$.

\begin{claim}\label{C-overlap}
Let $a,b\in W_3$. If $N_X(a)\cap N_X(b)\ne\emptyset$, then $a,b$ belong to the same component of $D_0(U)$.
\end{claim}
\begin{proof}
Suppose first that $N_X(a),N_X(b)$ are comparable. By symmetry we may suppose $N_X(a)\subseteq N_X(b)$. Choose $p$ as above for $a$. Since $b\notin W_1$, $U_p\nsubseteq N_X(b)$. Choose $x\in U_p\setminus N_X(b)$ and $y\in N_X(a)\setminus U_p$. Then $x\in U_p\setminus N_X(a)$, so $xy\in E(H)$. Thus $U_p,N_X(b)$ are incomparable and their differences are complete to each other in $H$ by Observation~\ref{homfacts}. Also $U_p\cap N_X(b)\supseteq U_p\cap N_X(a)\ne\emptyset$. By the preceding argument, $bu_p\in E(D_0(U))$. Since $au_p\in E(D_0(U))$, the assertion follows.

Suppose now that $N_X(a),N_X(b)$ are incomparable. If $N_X(a)\setminus N_X(b)$ is anticomplete to $N_X(b)\setminus N_X(a)$ in $H$, then by Observation~\ref{homfacts} it is anticomplete to $N_X(a)\cap N_X(b)$ in $H$. This contradicts the connectivity of $H[N_X(a)]$. Thus $N_X(a)\setminus N_X(b)$ is complete to $N_X(b)\setminus N_X(a)$ in $H$. Since $N_X(a)\cap N_X(b)\ne\emptyset$, Lemma~\ref{support} gives $a\sim b$ with the same argument as in the proof of $a\sim u_p$ above. Hence $ab\in E(D_0(U))$.
\end{proof}

Let $F$ be the graph on $W_3$ in which distinct vertices $a,b$ are adjacent if and only if $N_X(a)\cap N_X(b)\ne\emptyset$. For each component $C$ of $F$ let $S_C=\bigcup_{a\in V(C)}N_X(a)$. By Claim~\ref{C-overlap}, $V(C)$ lies in one component of $D_0(U)$. Thus there is a vertex $z\in B$ complete to $V(C)$ in $G$ by our assumption. For distinct $a,b\in V(C)$ with $ab\notin E(G)$, $azb$ is a floor-$ab$-path of length two. By Lemma~\ref{support}, every floor-$ab$-path is even.

Since $C$ is connected, we may write $V(C)=\{a_1,\ldots,a_t\}$ so that for each $i$ with $2\le i\le t$, there exists $j$ with $1\le j<i$ and $a_ia_j\in E(F)$. By the definition of $F$, $N_X(a_i)\cap\biggl(\bigcup_{j=1}^{i-1}N_X(a_j)\biggr)\ne\emptyset$ for $2\le i\le t$.

Since each $N_X(a_i)$ is a homogeneous set of $H$, by Observation~\ref{homfacts}, $S_C=\bigcup_{i=1}^t N_X(a_i)$ is a homogeneous set of $H$. Let $C,C'$ be distinct components of $F$. If $x\in S_C\cap S_{C'}$, then there exist $a\in V(C)$ and $b\in V(C')$ such that $ax,bx\in E(G)$. Hence $ab\in E(F)$, a contradiction. Thus $S_C\cap S_{C'}=\emptyset$.

Choose $x_C\in S_C$ for each component $C$ of $F$. For $W_3$ let $J$ be the subgraph of $H$ induced by these vertices and set $\lambda(a)=x_C$ for $a\in V(C)$. Then $J$ is a cograph and (i) holds as proved above. If $a\in V(C)$ and $b\in V(C')$ with $C\ne C'$, then $N_X(a),N_X(b)$ are disjoint and nonempty, and hence incomparable. Since $S_C,S_{C'}$ are complete or anticomplete to each other in $H$ (since they are homogeneous sets of $H$), for every $x\in N_X(a)$ and $x'\in N_X(b)$, $xx'\in E(H)$ if and only if $x_Cx_{C'}\in E(J)$. This proves (ii) and completes the proof.
\end{proof}

Throughout Lemmas~\ref{parity}, \ref{several} and~\ref{part} and their proofs, we assume that the hypotheses of Lemma~\ref{bands} hold. We retain all the notation of Lemma~\ref{bands} throughout these three lemmas and their proofs.

Fix the partition $U=W_1\cup W_2\cup W_3$ given by Lemma~\ref{bands}. Choose any $i\in\{1,2,3\}$ with $W_i\ne\emptyset$, and let $W=W_i$. Let $J$ and $\lambda:W\to V(J)$ be the cograph and the map given by Lemma~\ref{bands} for this $W$. Since $W\ne\emptyset$, $J$ is nonempty. The graph $H$ is the one defined in Lemma~\ref{support}. We call $\lambda(a)$ the {\em label} of $a\in W$. 

Fix a rooted binary tree $T$ for $J$ as above. Let $D$ be the graph on $W$ with $E(D)=\{ab\in E(G[W]):\lambda(a)\ne\lambda(b)\}$. For $b\in B$ let $\Lambda_b=\{\lambda(a):a\in N_W(b)\}$. For $S\subseteq W$ let $\lambda(S)=\{\lambda(a):a\in S\}$.

\begin{observation}\label{label-comp}
Every component of $D$ has a common neighbor in $B$. Let $a,a'\in W$ with distinct labels. If $a\sim a'$, then $\lambda(a)\lambda(a')\in E(J)$. Conversely, suppose $\lambda(a)\lambda(a')\in E(J)$. If $a,a'$ belong to the same component of $D$, then $a\sim a'$; otherwise $a\not\sim a'$ and $N_X(a)\cap N_X(a')=\emptyset$.
\end{observation}
\begin{proof}
Since $W\subseteq U$, Lemma~\ref{bands}(ii) implies that every edge of $D$ is an edge of $D_0(U)$. Thus each component of $D$ is contained in one component of $D_0(U)$ and hence has a common neighbor in $B$. By Lemmas~\ref{bands}(ii) and~\ref{support}, if $a\sim a'$, then the path $aa'$ of length one gives $\lambda(a)\lambda(a')\in E(J)$. 

Conversely, suppose $\lambda(a)\lambda(a')\in E(J)$. If $a\not\sim a'$, Lemmas~\ref{bands}(ii) and~\ref{support} imply that every floor-$aa'$-path is odd. If $a,a'$ belong to the same component of $D$, a common neighbor in $B$ gives a floor-$aa'$-path of length two, a contradiction. Thus in this case $a\sim a'$. If they belong to different components, then $a\not\sim a'$, since otherwise $aa'\in E(D)$. Since $G[B]$ is connected, a floor-$aa'$-path exists. If $N_X(a)\cap N_X(a')\ne\emptyset$, it is even by Lemma~\ref{support}, a contradiction.
\end{proof}

\begin{lemma}\label{parity}
Let $b_0b_1\cdots b_r$ be an induced path in $B$ with
$r\geq1$. Let $p\in N_W(b_0)$ and $q\in N_W(b_r)$ have different
labels. Suppose that $N_G(p)\cap\{b_0,\ldots,b_r\}=\{b_0\}$ and $N_G(q)\cap\{b_0,\ldots,b_r\}=\{b_r\}$. Then $\lambda(p)\lambda(q)\in E(J)$ if and only if $r$ is odd.
\end{lemma}
\begin{proof}
Since $\lambda(p)\ne\lambda(q)$, by Lemma~\ref{bands}(ii) we may choose $x\in N_X(p)\setminus N_X(q)$ and $x'\in N_X(q)\setminus N_X(p)$. Moreover, $xx'\in E(H)$ if and only if $\lambda(p)\lambda(q)\in E(J)$. Suppose first that $p\not\sim q$. By the hypothesis on the neighbors of $p,q$, $pb_0b_1\cdots b_rq$ is a floor-$pq$-path of length $r+2$. By Lemma~\ref{support}, $xx'\in E(H)$ if and only if $r+4$ is odd. 

Suppose now that $p\sim q$. By Observation~\ref{label-comp}, $\lambda(p)\lambda(q)\in E(J)$. If $r$ is even, then $r\ge2$ and $pb_0b_1\cdots b_rqp$ is an induced cycle of odd length $r+3\ge5$, a contradiction. Thus $r$ is odd.
\end{proof}

\begin{lemma}\label{several}
Let $Z$ consist of the vertices $b\in N_B(W)$ with
$|\Lambda_b|\ge2$ and $N_W(b)$ meeting at least two components of $D$.
Then $\mu(Z)\le2$.
\end{lemma}

\begin{proof}
We may suppose $Z\ne\emptyset$. We first prove that
\begin{equation}\label{label-disconnected}
 J[\Lambda_b]\text{ is disconnected for every }b\in Z.
\end{equation}
Fix $b\in Z$. We first show that for all $u,v\in N_W(b)$ with $\lambda(u)\lambda(v)\in E(J)$, $ uv\in E(D)$.
Indeed, let $u,v$ be any two such vertices whose labels are adjacent in $J$. Their labels are distinct. By Lemma~\ref{bands}(ii), $N_X(u)$ and $N_X(v)$ are incomparable, and $N_X(u)\setminus N_X(v)$ is complete to $N_X(v)\setminus N_X(u)$ in $H$. If $u\not\sim v$, then $ubv$ is an induced path with interior in $B$. By Lemma~\ref{support} this path has odd length, whereas its length is two. Hence $u\sim v$, and $uv\in E(D)$.

Since $b\in Z$, choose $p,q\in N_W(b)$ in different components of $D$. Suppose that $J[\Lambda_b]$ is connected. Suppose first that $\lambda(p)\ne\lambda(q)$. Choose a shortest path $i_0i_1\cdots i_\ell$ in $J[\Lambda_b]$ from $i_0=\lambda(p)$ to $i_\ell=\lambda(q)$. Set $a_0=p$ and $a_\ell=q$. For each $1\le h<\ell$, choose $a_h\in N_W(b)$ with $\lambda(a_h)=i_h$.  The vertices $a_0,\ldots,a_\ell$ are distinct since their labels are distinct. For each $1\le h\le\ell$, the edge $i_{h-1}i_h$ gives $a_{h-1}a_h\in E(D)$ by the implication above. Thus $a_0a_1\cdots a_\ell$ is a $pq$-path in $D$, contrary to the choice of $p,q$.

It remains to consider $\lambda(p)=\lambda(q)=i$, say. Since $J[\Lambda_b]$ is connected and $|\Lambda_b|\ge2$, $i$ has a neighbor $j$ in $J[\Lambda_b]$. Choose $a\in N_W(b)$ with $\lambda(a)=j$. Applying the same implication to $p,a$ and to $q,a$ gives $pa,qa\in E(D)$. Thus $paq$ is a $pq$-path in $D$, again a contradiction. This proves~\eqref{label-disconnected}.

\begin{claim}\label{obstruction}
Let $Q$ be an $\omega$-clique in $Z$ and let
$\emptyset\ne N\subsetneq Q$. Then
$M=\bigcup_{u\in Q\sm N}N_W(u)$ is not complete to $N$.
\end{claim}

\begin{proof}
Suppose $M$ is complete to $N$. Since $Q\setminus N\ne\emptyset$ and $W$ covers $Z$, $M\ne\emptyset$. Choose $a\in M$ with $|N_Q(a)|$ maximum. Since $|Q|=\omega$, there exists $u\in Q\setminus N_Q(a)$, for otherwise $Q\cup\{a\}$ is an $(\omega+1)$-clique. Since $a$ is complete to $N$, $u\notin N$. We prove that $a$ is complete to $N_W(u)$.
Let $p\in N_W(u)$. Then $p\in M$ and $u\in N_Q(p)\setminus N_Q(a)$. By the choice of $a$, $|N_Q(p)|\le |N_Q(a)|$. Thus there exists $v\in N_Q(a)\setminus N_Q(p)$. Since $p$ is complete to $N$, $v\notin N$. Choose $w\in N$. Suppose $a\not\sim p$. Since $Q$ is a clique, $vu$ is an edge. By the choices of $u,v$, neither $au$ nor $pv$ is an edge. Moreover, $a,p\in M$, so both are adjacent to $w$. Thus $avup$ and $awp$ are floor-$ap$-paths of lengths three and two, respectively, contrary to Lemma~\ref{support}. Thus $a$ is complete to $N_W(u)$.

Since $a$ is complete to $N_W(u)$, by Observation~\ref{label-comp}, $\lambda(a)$ is adjacent in $J$ to every member of $\Lambda_u\setminus\{\lambda(a)\}$. If $\lambda(a)\in\Lambda_u$, then $J[\Lambda_u]$ is connected, contrary to~\eqref{label-disconnected}. Hence $\lambda(a)\notin\Lambda_u$. It follows that $ap\in E(D)$ for every $p\in N_W(u)$. Thus $N_W(u)$ lies in the component of $D$ containing $a$, contrary to $u\in Z$.
\end{proof}

We now prove that $\mu(Z)\le2$. For each node $t$ of $T$, let $Z(t)=\{b\in Z:\Lambda_b\subseteq L(t)\}$. We prove by induction on $|L(t)|$ that
\begin{equation}\label{node-bound}
 \mu(Z(t))\le2.
\end{equation}
If $t$ is a leaf, then $Z(t)=\emptyset$ since $|\Lambda_b|\ge2$ for every $b\in Z$. Suppose $t$ is an internal node and~\eqref{node-bound} holds for all nodes with fewer leaves. Let $t_1,t_2$ be the children of $t$. For $r=1,2$ put $T_r=L(t_r)$ and $Z_r=Z(t_r)$. Let $Z_0=Z(t)\setminus(Z_1\cup Z_2)$. Thus $b\in Z_0$ if and only if $b\in Z(t)$ and $\Lambda_b$ meets both $T_1$ and $T_2$. For each $r\in\{1,2\}$, induction gives a map $f_r:Z_r\to\{1,2\}$ such that for any $\omega$-clique $Q$ in $Z_r$, $f_r(Q)=\{1,2\}$.

\noindent\textit{Case 1.} $t$ is a union node.

Let $Q$ be an $\omega$-clique in $Z(t)$. Choose $a\in W$ maximizing $|N_Q(a)|$. Since $W$ covers $Q$, $N_Q(a)\ne\emptyset$. Hence $\lambda(a)\in L(t)$. By symmetry we may suppose that $\lambda(a)\in T_1$. For each $q\in W$ with $\lambda(q)\in T_2$, we have $N_Q(q)\subseteq N_Q(a)$. Indeed, if $v\in N_Q(q)\setminus N_Q(a)$, then since $|N_Q(q)|\le |N_Q(a)|$ and $v$ belongs only to $N_Q(q)$, there is a vertex $u\in N_Q(a)\setminus N_Q(q)$. Applying Lemma~\ref{parity} to $uv$ and $a,q$ gives $\lambda(a)\lambda(q)\in E(J)$, contrary to the fact that $T_1$ is anticomplete to $T_2$.

Let $N=\{v\in Q:\Lambda_v\cap T_2\ne\emptyset\}$. Since for each $q\in W$ with $\lambda(q)\in T_2$, $N_Q(q)\subseteq N_Q(a)$, we have $N\subseteq N_Q(a)$. Also $N_Q(a)\subsetneq Q$, since otherwise $Q\cup\{a\}$ would be an $(\omega+1)$-clique. Suppose $N\ne\emptyset$. By Claim~\ref{obstruction}, there exist $u\in Q\setminus N$, $p\in N_W(u)$ and $v\in N$ such that $p\not\sim v$. Choose $q\in N_W(v)$ with $\lambda(q)\in T_2$. Since $u\notin N$, $\lambda(p)\in T_1$ and $q\not\sim u$. Thus $p$ is adjacent only to $u$ on the path $uv$, and $q$ is adjacent only to $v$. Clearly $\lambda(p)\ne\lambda(q)$. By Lemma~\ref{parity} applied to $uv$, $\lambda(p)\lambda(q)\in E(J)$, a contradiction. Thus $N=\emptyset$ and $Q\subseteq Z_1$.
Thus every $\omega$-clique in $Z(t)$ lies in $Z_1$ or $Z_2$. Define a map $f:Z(t)\to\{1,2\}$ by $f(b)=f_1(b)$ if $b\in Z_1$, $f(b)=f_2(b)$ if $b\in Z_2$, and $f(b)=1$ if $b\in Z_0$.
It is certain that for every $\omega$-clique $Q$ in $Z(t)$, $f(Q)=\{1,2\}$, and so $\mu(Z(t))\leq2$. This proves~\eqref{node-bound} in Case 1.

\smallskip
\noindent\textit{Case 2.} $t$ is a join node.

If $b\in Z_0$, then $\Lambda_b$ meets both $T_1,T_2$. Since $T_1$ is complete to $T_2$, $J[\Lambda_b]$ is connected, contrary to~\eqref{label-disconnected}. Thus $Z_0=\emptyset$.
Let $Q$ be an $\omega$-clique in $Z_1$. Suppose $z\in Z_2$ has a neighbor in $Q$ in $G$. Then $z$ is not complete to $Q$, since $\omega(G)\le\omega$. Thus $\emptyset\ne N_Q(z)\subsetneq Q$. By Claim~\ref{obstruction} with $N=N_Q(z)$, choose $u\in Q\setminus N$, $p\in N_W(u)$ and $v\in N$ such that $p\not\sim v$. Choose $q\in N_W(z)$. Since $\lambda(p)\in T_1$ and $\lambda(q)\in T_2$, $p\not\sim z$ and $q$ is anticomplete to $\{u,v\}$. Now $uvz$ is an induced path of length two. By Lemma~\ref{parity}, $\lambda(p)\lambda(q)\notin E(J)$, a contradiction. Thus each $\omega$-clique in $Z_1$ is anticomplete to $Z_2$, and similarly, each $\omega$-clique in $Z_2$ is anticomplete to $Z_1$. 

For $r\in\{1,2\}$, let $A_r$ be the set of vertices that belong to an $\omega$-clique contained in $Z_r$. Since $Z_0=\emptyset$, we may define a map $f:Z(t)\to\{1,2\}$ by $f(b)=f_1(b)$ if $b\in A_1$, $f(b)=f_2(b)$ if $b\in A_2$, $f(b)=1$ if $b\in Z_1\setminus A_1$, and $f(b)=2$ if $b\in Z_2\setminus A_2$.
It is certain that $f(Q)=\{1,2\}$ for every $\omega$-clique $Q$ in $Z(t)$, and so $\mu(Z(t))\le2$. This completes the induction of (\ref{node-bound}). 

Applying (\ref{node-bound}) with $t$ as the root of $T$, we have $\mu(Z)\le2$.
\end{proof}

\begin{lemma}\label{part}
We have $\mu(N_B(W))\leq 2+6\phi(\omega)$.
\end{lemma}

\begin{proof} 
For $W'\subseteq W$ and $C\subseteq B$ such that $W'$ covers $C$, we show that 
\begin{equation}\label{single-cover}
 \mbox{if $|\lambda(W')|=1$ or $W'$ lies in one component of $D$, then $\mu(C)\le\phi(\omega)$}.
\end{equation}
Suppose that one of these two conditions holds. Let $a,a'\in W'$ be nonadjacent. If $\lambda(a)=\lambda(a')$, then every floor-$aa'$-path is even by Lemma~\ref{bands}(i). If $W'$ lies in one component of $D$, then by Observation~\ref{label-comp} there is a vertex $z\in B$ complete to $W'$. Since $aza'$ has length two, every floor-$aa'$-path is even by Lemma~\ref{support}. Since $C\subseteq B$, every induced $aa^\prime$-path with interior in $C$ is a floor-$aa^\prime$-path. In particular every induced $aa'$-path through $C$ is even. Thus $(W',C)$ is an even-path covering pair. Since $\omega(W')\le\omega$, Lemma~\ref{evenbound} gives~\eqref{single-cover}.

Let $\mathcal K$ be the family of vertex sets of the components of $D$. 
Let $B_1=\{b\in N_B(W):|\Lambda_b|=1\}$, and let $B_2$ consist of the vertices $b\in N_B(W)\setminus B_1$ for which $N_W(b)$ meets at least two members of $\mathcal K$. Let $R=N_B(W)\setminus(B_1\cup B_2)$.
For each $b\in R$, let $K(b)$ be the unique member of $\mathcal K$ containing $N_W(b)$, and clearly $|\Lambda_b|\ge2$.

For each $b\in R$, in $T$ let $v_{K(b)}$ and $v_b$ be the lowest common ancestors of $\lambda(K(b))$ and $\Lambda_b$, respectively. Since $2\le|\Lambda_b|$ and $\Lambda_b\subseteq\lambda(K(b))$, both nodes are internal and $v_b$ is either $v_{K(b)}$ or a proper descendant of $v_{K(b)}$. We prove that
\begin{equation}\label{Kjoin}
 v_{K(b)}\text{ is a join node}.
\end{equation}
Let $t_1,t_2$ be the children of $v_{K(b)}$. We can choose $a,a'\in K(b)$ with $\lambda(a)\in L(t_1)$ and $\lambda(a')\in L(t_2)$. Since $D[K(b)]$ is connected, choose a path $a_0a_1\cdots a_s$ in $D[K(b)]$ with $a_0=a$ and $a_s=a'$. Let $h$ be the least index with $\lambda(a_h)\in L(t_2)$. Then $h\ge1$ and $\lambda(a_{h-1})\in L(t_1)$. Since $a_{h-1}a_h\in E(D)$, their labels are distinct and adjacent in $J$ by Observation~\ref{label-comp}. Their lowest common ancestor is $v_{K(b)}$, so $v_{K(b)}$ is a join node. This proves~\eqref{Kjoin}.

Let $B_3$ consist of the vertices $b\in R$ for which $v_b$ is a proper descendant of $v_{K(b)}$, and let $B_4=R\setminus B_3$. Thus $v_b=v_{K(b)}$ for each $b\in B_4$.
Thus $N_B(W)=B_1\cup B_2\cup B_3\cup B_4$.

\smallskip

\begin{claim}\label{C-two}
$\mu(B_1)\le2\phi(\omega)$ and $\mu(B_2)\le2$.
\end{claim}
\begin{proof}
For each $i\in V(J)$ let $S_i=\{b\in B_1:\Lambda_b=\{i\}\}$. Since $\{a\in W:\lambda(a)=i\}$ covers $S_i$, we have $\mu(S_i)\le \phi(\omega)$ by~\eqref{single-cover}.

Let $i,j\in V(J)$ be distinct, and let $b\in S_i$, $c\in S_j$. Choose $p\in N_W(b)$ and $q\in N_W(c)$. Then $\lambda(p)=i$, $\lambda(q)=j$, $p\not\sim c$ and $q\not\sim b$. If $b\sim c$, then $ij\in E(J)$ by Lemma~\ref{parity} applied to $bc$. If $brc$ is an induced path with $r\in S_l$ and $l\in V(J)\setminus\{i,j\}$, then $p\not\sim r$ and $q\not\sim r$. By Lemma~\ref{parity} applied to $brc$, $ij\notin E(J)$.  Thus the nonempty $S_i$ satisfy both hypotheses of Lemma~\ref{assembly} with the corresponding induced subgraph of $J$. Hence $\mu(B_1)\le2\phi(\omega)$. 

By the definition of $B_2$, Lemma~\ref{several} gives $\mu(B_2)\le2$.
\end{proof}

\begin{claim}\label{C-different}
Let $b,c\in B_3\cup B_4$ with $b\sim c$ and $K(b)\ne K(c)$. For all $i\in\Lambda_b$ and $j\in\Lambda_c$, either $i=j$ or $ij\in E(J)$.
\end{claim}
\begin{proof}
Let $i\in\Lambda_b$ and $j\in\Lambda_c$ with $i\ne j$. Choose $p\in N_W(b)$ and $q\in N_W(c)$ with $\lambda(p)=i$ and $\lambda(q)=j$. Since $N_W(b)\subseteq K(b)$, $N_W(c)\subseteq K(c)$ and $K(b)\cap K(c)=\emptyset$, $p\not\sim c$ and $q\not\sim b$. By Lemma~\ref{parity} applied to $bc$, $ij\in E(J)$.
\end{proof}

\smallskip

For each $b\in B_3$, since $v_b$ is a proper descendant of $v_{K(b)}$, there is a unique $r(b)\in\{1,2\}$ such that all members of $\Lambda_b$ lie below child $r(b)$ of $v_{K(b)}$.

\begin{claim}\label{C-index}
Let $b,c\in B_3$ with $b\sim c$ and $K(b)\ne K(c)$. Then $v_{K(b)}=v_{K(c)}$ and $r(c)=3-r(b)$.
\end{claim}
\begin{proof}
Let $K=K(b)$ and $L=K(c)$. Choose $\beta\in K$ with $\lambda(\beta)$ below child $3-r(b)$ of $v_K$. Then $\beta\not\sim b$ since $\lambda(\beta)\notin\Lambda_b$. By~\eqref{Kjoin}, $\lambda(\beta)$ is adjacent to every member of $\Lambda_b$. Since $N_W(b)\subseteq K$, $\beta$ is complete to $N_W(b)$ by Observation~\ref{label-comp}. 

We prove that $N_J(\lambda(\beta))\cap\Lambda_c=\emptyset$.
Suppose there exists $d\in N_W(c)$ such that $\lambda(\beta)\lambda(d)\in E(J)$. Since $|\Lambda_b|\ge2$, choose $a\in N_W(b)$ with $\lambda(a)\ne\lambda(d)$. By Claim~\ref{C-different}, $\lambda(a)\lambda(d)\in E(J)$. Since $\beta,a\in K$ and $d\in L$, Observation~\ref{label-comp} gives $d\not\sim\beta$, $d\not\sim a$ and
\[
 N_X(d)\cap(N_X(\beta)\cup N_X(a))=\emptyset.
\]
Also $\beta,a\notin N_W(c)$ and $d\notin N_W(b)$. Since $\beta\not\sim b$ and $\beta\sim a$, $\beta abcd$ is an induced path.

By Lemma~\ref{bands}(ii), $N_X(\beta)$ and $N_X(a)$ are incomparable. Choose $x\in N_X(\beta)\setminus N_X(a)$ and $z\in N_X(d)$. Then $x\not\sim d$ and $z$ is anticomplete to $\{\beta,a\}$. By our choice of $x$, $x\not\sim a$. Since $X$ is anticomplete to $B$, the only possible chord of $x\beta abcdz$ is $xz$. If $xz\in E(G)$, these seven vertices induce an odd hole. Thus $xz\notin E(G)$ and the path is induced. Since it has length six, $xz\notin E(H)$ by Lemma~\ref{support}. But $x\in N_X(\beta)\setminus N_X(d)$ and $z\in N_X(d)\setminus N_X(\beta)$. Since $\lambda(\beta)\lambda(d)\in E(J)$, Lemma~\ref{bands}(ii) gives $xz\in E(H)$, a contradiction. Thus $N_J(\lambda(\beta))\cap\Lambda_c=\emptyset$.

Let $j\in\Lambda_c$. If $j$ is not below $v_K$, then the lowest common ancestor of $j$ and $i$ is the same for every leaf $i$ below $v_K$. Since $\lambda(\beta)$ is adjacent to every member of $\Lambda_b$ and $N_J(\lambda(\beta))\cap\Lambda_c=\emptyset$, we have $j\notin\Lambda_b$, and so Claim~\ref{C-different} implies that $j$ is complete to $\Lambda_b$ in $J$. Thus $j$ is also adjacent to $\lambda(\beta)$ since the lowest common ancestor of $j$ and $i$ is the same for every leaf $i$ below $v_K$, contrary to $N_J(\lambda(\beta))\cap\Lambda_c=\emptyset$. So $j$ is below $v_K$. If $j$ is below child $r(b)$ of $v_K$, then again $j$ is adjacent to $\lambda(\beta)$ by~\eqref{Kjoin}, a contradiction. Thus every member of $\Lambda_c$ is below child $3-r(b)$ of $v_K$.

Since $\Lambda_b$ and $\Lambda_c$ lie below different children of $v_K$, $v_K$ is the lowest common ancestor of $\Lambda_b\cup\Lambda_c$. By symmetry $v_L$ is also the lowest common ancestor of this set. Thus $v_K=v_L$ and $r(c)=3-r(b)$. This proves the claim.
\end{proof}

\begin{claim}\label{third}
$\mu(B_3)\le2\phi(\omega)$.
\end{claim}
\begin{proof}
For $r=1,2$, let $B_{3,r}=\{b\in B_3:r(b)=r\}$. For each $K\in\mathcal K$, let $S_{r,K}=\{b\in B_{3,r}:K(b)=K\}$. Since $K$ covers $S_{r,K}$, where $K\in\mathcal{K}$, we have $\mu(S_{r,K})\le\phi(\omega)$ by~\eqref{single-cover}. By Claim~\ref{C-index}, for fixed $r$ the sets $S_{r,K}$ are pairwise anticomplete. So for $r\in \{1,2\}$, $\mu(B_{3,r})=\mu(\bigcup_{K\in \mathcal{K}}S_{r,K})\le\phi(\omega)$, and hence $\mu(B_3)\le2\phi(\omega)$.
\end{proof}

It remains to bound $\mu(B_4)$. We shall apply Lemma~\ref{assembly} to the following groups. For each $K\in\mathcal{K}$, let $S_K=\{b\in B_4:K(b)=K\}$. Since $K$ covers $S_K$, $\mu(S_K)\le \phi(\omega)$ by~\eqref{single-cover}.

Let $J^*$ be the graph on these sets $\{K\in\mathcal{K}:S_K\ne\emptyset\}$ in which distinct $K,L$ are adjacent if and only if the lowest common ancestor of $v_K,v_L$ is a join node. In particular, if $v_K=v_L$ or one is an ancestor of the other, then $KL\in E(J^*)$ by~\eqref{Kjoin}.

\begin{claim}\label{aux-cograph}
$J^*$ is a cograph.
\end{claim}
\begin{proof}
For each node $t$ of $T$ let $J^*_t$ be the subgraph of $J^*$ induced by the set $\{K\in V(J^*):\mbox{ $v_K$ is in the subtree rooted at $t$}\}$. If $t$ is a leaf of $T$, then $V(J^*_t)=\emptyset$. Let $t$ be a node of $T$ which has children $t_1,t_2$ and suppose $J^*_{t_1},J^*_{t_2}$ are cographs. By definition, $V(J^*_{t_1})$ and $V(J^*_{t_2})$ are complete or anticomplete to each other according as $t$ is a join or a union node of $T$. It is certain that $V(J_t^*)\setminus (V(J_{t_1}^*)\cup V(J_{t_2}^*))$ is a clique in $J_t^*$ and it is complete to $V(J^*_{t_1})\cup V(J^*_{t_2})$ by (\ref{Kjoin}).  Thus $J^*_t$ is a cograph. By induction, taking $t$ to be the root proves the claim.
\end{proof}

\begin{claim}\label{fourth}
$\mu(B_4)\le2\phi(\omega)$.
\end{claim}
\begin{proof}
By Claim~\ref{aux-cograph}, it suffices to verify (i) and (ii) of Lemma~\ref{assembly} for $J^*$ and the groups $S_K$.

Let $K,L\in V(J^*)$ be distinct, and let $b\in S_K$ and $c\in S_L$. If $KL\notin E(J^*)$, then the lowest common ancestor of $v_K$ and $v_L$ is a union node. By (\ref{Kjoin}), $v_K$ is not an ancestor of $v_L$, and $v_L$ is not an ancestor of $v_K$ in $T$. Thus $\Lambda_b$ and $\Lambda_c$ are disjoint and anticomplete to each other in $J$. By Claim~\ref{C-different}, $b\not\sim c$. Thus if there is an edge between $S_K$ and $S_L$, then $KL\in E(J^*)$, and (i) holds.

Suppose $KL\in E(J^*)$. We prove that there exist $p\in N_W(b)$ and $q\in N_W(c)$ with $\lambda(p)\lambda(q)\in E(J)$.
Since $v_b=v_K$, each child subtree of $v_K$ contains a label in $\Lambda_b$, and similarly each child subtree of $v_L$ contains a label in $\Lambda_c$. We first choose $i\in\Lambda_b$ and $j\in\Lambda_c$ in the following way.

If $v_K$ is not an ancestor of $v_L$ and $v_L$ is not an ancestor of $v_K$, choose any $i\in\Lambda_b$ and $j\in\Lambda_c$. Their lowest common ancestor is that of $v_K,v_L$, a join node since $KL\in E(J^*)$. If $v_K=v_L$, choose $i$ below the first child and $j$ below the second child of this common node. Their lowest common ancestor is $v_K$, a join node by~\eqref{Kjoin}.

If $v_K$ is a proper ancestor of $v_L$, choose $i$ below the child of $v_K$ whose subtree does not contain $v_L$, and take any $j\in\Lambda_c$. Their lowest common ancestor is $v_K$. If $v_L$ is a proper ancestor of $v_K$, take any $i\in\Lambda_b$ and choose $j$ below the child of $v_L$ whose subtree does not contain $v_K$. Their lowest common ancestor is $v_L$. In both cases this node is a join node by~\eqref{Kjoin}.

Thus in all cases $ij\in E(J)$. By the definitions of $\Lambda_b,\Lambda_c$, we can now choose $p\in N_W(b)$ and $q\in N_W(c)$ with $\lambda(p)=i$ and $\lambda(q)=j$, as required.

Suppose $brc$ is an induced path with $r\in S_{K'}$ and $K'\in V(J^*)\setminus\{K,L\}$. If $KL\in E(J^*)$, choose $p\in N_W(b)$ and $q\in N_W(c)$ with $\lambda(p)\lambda(q)\in E(J)$ as above. Since $N_W(b)\subseteq K$, $N_W(r)\subseteq K^\prime$, $N_W(c)\subseteq L$ and $K,L,K'$ are pairwise disjoint, $p$ is anticomplete to $\{r,c\}$ and $q$ is anticomplete to $\{b,r\}$. By Lemma~\ref{parity} applied to $brc$, $\lambda(p)\lambda(q)\notin E(J)$, a contradiction. Thus $KL\notin E(J^*)$. This verifies (ii). By Lemma~\ref{assembly} with $q=\phi(\omega)$, $\mu(B_4)\le2\phi(\omega)$.
\end{proof}

By Claims~\ref{C-two}, \ref{third} and~\ref{fourth}, we have $\mu(N_B(W))\le\sum_{r=1}^4\mu(B_r)
\le 2\phi(\omega)+2+2\phi(\omega)+2\phi(\omega)=2+6\phi(\omega)$.
This proves the lemma.
\end{proof}

For each integer $k\ge4$ let $\mathcal M(k)=\{2^i:i\ge0,\ 2^i\leq k-1\}$,
where $i$ is an integer. For each such $k$, define $$\varphi(k)=1+3\phi(k-1)+6|\mathcal M(k)|(2+6\phi(k)).$$

\begin{lemma}\label{level}
Let $\lev$ be a levelling in $G$ satisfying the parent rule at $L_i$
for $0\leq i\leq d-2$. Then $\mu(L_d)\leq \varphi(\omega)$.
\end{lemma}
\begin{proof}
If $d=0$, then $|L_d|=1$. If $d=1$, then the vertex of $L_0$ is complete to $L_d$ and hence $\omega(L_d)\le\omega-1$. In either case $\mu(L_d)\le1\le \varphi(\omega)$.

Suppose $d\ge2$. Let $B$ be the vertex set of an arbitrary component of $G[L_d]$ and let $A=N_{L_{d-1}}(B)$. Choose $X$ so that $X$ is inclusion-minimal in $L_{d-2}$ covering $A$. Replace $L_{d-2},L_{d-1},L_d$ by $X,A,B$, respectively. Since $A$ covers $B$ and $X$ covers $A$, $(L_0,\cdots,X,A,B)$ is still a levelling in $G$. When $d=2$, $X=L_0$.  By the choice of $A,B$, $G[B]$ is connected and $B$ covers $A$.

In order to apply Lemma~\ref{front}, let $U\subseteq A$ be such that every component of $D_0(U)$ has a common neighbor in $B$. 
\begin{claim}\label{band-sum}
$\mu(N_B(U))\le3|\mathcal M(\omega)|(2+6\phi(\omega))$.
\end{claim}
\begin{proof}
For each $a\in U$, $1\le\omega(N_X(a))\le\omega-1$. For any integer $l\geq0$, let $U_l=\{a\in U:l\le\omega(N_X(a))<2l\}$. Clearly $U=\bigcup_{l\in\mathcal M(\omega)}U_l$.

Let $m\in\mathcal M(\omega)$ with $U_m\ne\emptyset$. Since $D_0(U_m)=D_0(U)[U_m]$, each component of $D_0(U_m)$ lies in one component of $D_0(U)$ and hence has a common neighbor in $B$. Applying Lemma~\ref{bands} with $U_m$ in place of $U$, we obtain a partition $U_m=W_1\cup\cdots\cup W_r$ with $1\le r\le3$. For each $i\in\{1,\ldots,r\}$, take $W=W_i$ and use the corresponding cograph $J$ and map $\lambda$ given by Lemma~\ref{bands}. Lemma~\ref{part} gives $\mu(N_B(W_i))\le 2+6\phi(\omega)$. Since $N_B(U_m)=\bigcup_{i=1}^r N_B(W_i)$, we have $\mu(N_B(U_m))\le\sum_{i=1}^r\mu(N_B(W_i))\le3(2+6\phi(\omega))$.
Since $N_B(U)=\bigcup_{m\in\mathcal M(\omega)}N_B(U_m)$, $\mu(N_B(U))\le3|\mathcal M(\omega)|(2+6\phi(\omega))$.
\end{proof}

Since $U$ was arbitrary, Claim~\ref{band-sum} verifies the hypothesis of Lemma~\ref{front}. By Lemma~\ref{front} with $b(\omega)=3|\mathcal M(\omega)|(2+6\phi(\omega))$ and by the definition of $\varphi$, $\mu(B)\le1+3\phi(\omega-1)+2b(\omega)=\varphi(\omega)$. Since distinct components of $G[L_d]$ are anticomplete, $\mu(L_d)\le \varphi(\omega)$.
\end{proof}

\begin{lemma}\label{onestep}
 $\chi(G)\le12\varphi(\omega)n$.
\end{lemma}
\begin{proof}
We may suppose $|V(G)|\geq2$. Let $C$ be the vertex set of any component of $G$. Let $v\in C$ and for each integer $i\ge0$ let $L_i=\{x\in C:d_G(v,x)=i\}$. For each nonempty $L_i$ with $i\ge1$, $(L_0,\ldots,L_i)$ is a levelling.  By Lemma~\ref{ssclean}, there exists a levelling $(M_0,\ldots,M_i)$ in $G$ such that $\chi(M_i)\ge\chi(L_i)/6$ and the parent rule holds at $M_j$ for $0\le j\le i-2$. By Lemma~\ref{level}, $\mu(M_i)\le \varphi(\omega)$. Each part in a partition witnessing $\mu(M_i)$ has clique number less than $\omega$ and hence is $n$-colorable. Thus $\chi(L_i)\le6\chi(M_i)\le6n\mu(M_i)\le6\varphi(\omega)n$, and so $\chi(G)\leq12\varphi(\omega)n$.
\end{proof}

\begin{proof}[\bfseries Proof of Theorem~\ref{main}]
Let $G$ be an odd-hole-free graph and let $k$ be an integer such that $\omega(G)\leq k$. We first prove the following claim.
\begin{claim}\label{C-final}
For every integer $c\ge1$, we have $\phi(c)\le c^{2\log_2 c+2}$.
\end{claim}
\begin{proof}
We prove the claim by induction on $c$. For $c=1,2,3$ the inequality follows from $\phi(1)=1$, $\phi(2)=2$ and $\phi(3)=4$. Suppose $c\ge4$ and the claim holds for every smaller positive integer. Let $q=\lfloor c/2\rfloor$. For $q<i\le c$ we have $\lfloor i/2\rfloor\le q$. Since $\phi$ is nondecreasing, by the definition of $\phi(c)$, we have $\phi(i)-\phi(i-1)\le4c^2\phi(q)$ for $i\ge4$. This also holds for $i=3$ since $\phi(3)-\phi(2)=2$. Thus $\phi(c)=\phi(q)+\sum_{i=q+1}^{c}(\phi(i)-\phi(i-1))
\le(1+4(c-q)c^2)\phi(q)$.
Since $c-q\le(c+1)/2$ and $c\ge4$, $1+4(c-q)c^2\le1+2(c+1)c^2\le c^4$. By induction and $q\le c/2$, we have that $\phi(c)\le c^4q^{2\log_2 q+2}\le c^4(c/2)^{2\log_2 c}
=c^{2\log_2 c+2}$.
\end{proof}

Let $f(x)=4x(\log_2 x)^2$ for $x\ge1$. We next prove that
\begin{equation}\label{step-cost}
 12\varphi(c)\le2^{f(c)-f(c-1)}\quad\text{for every integer }c\ge4.
\end{equation}
Let $c\ge4$ be an integer. Since $\mathcal M(c)\subseteq\{1,\ldots,c-1\}$ and $1\le \phi(c-1)\le \phi(c)$, by the definition of $\varphi$, we have $\varphi(c)\le4\phi(c)+6c(2\phi(c)+6\phi(c))=(4+48c)\phi(c)\le52c\phi(c)$.
Let $L=\log_2 c$ and $M=\log_2(c-1)$. By Claim~\ref{C-final}, $12\varphi(c)\le624c^{2L+3}$. Since $624<2^{10}$, $\log_2(12\varphi(c))\le2L^2+3L+10$.

It is certain that $\log_2(1+t)\ge t$ for $0\le t\le1$. Taking $t=1/(c-1)$ gives $(c-1)(L-M)\ge1$. Also $M\ge L-1$ since $c-1\ge c/2$. Thus $f(c)-f(c-1)=4L^2+4(c-1)(L-M)(L+M)\ge4L^2+8L-4$.
Since $L\ge2$, $2L^2+5L-14\ge0$. Hence $f(c)-f(c-1)\ge2L^2+3L+10\ge\log_2(12\varphi(c))$. This proves~\eqref{step-cost}.

We now apply Lemma~\ref{onestep} to complete the proof. We prove by induction on $k\ge1$ that $\chi(G)\le2^{f(k)}$. Clearly, it holds for $k=1$ or 2. If $k=3$, then $\chi(G)\le4$ by Lemma~\ref{T-1}. Thus the assertion holds for $k=1,2,3$. Suppose $k\ge4$ and the assertion holds for $k-1$.  For every $S\subseteq V(G)$ with $\omega(S)<k$, by induction, $\chi(S)\le2^{f(k-1)}$. 

Let $m=\lfloor2^{f(k-1)}\rfloor$. Since $\chi(S)$ is an integer, $\chi(S)\le m$. We may apply Lemma~\ref{onestep} to $G$ with clique bound $k$ and color bound $m$. By \eqref{step-cost},
\[
 \chi(G)\le12\varphi(k)m\le2^{f(k)-f(k-1)}2^{f(k-1)}=2^{f(k)}.
\]
This completes the induction.  Therefore $\chi(G)\le 2^{f(\omega(G))}$.
\end{proof}

\medskip
\noindent\textbf{Declaration of generative AI use}

Our proof is based on the method of levellings used by Scott and Seymour~\cite{SS} for odd-hole-free graphs. We modified their method and used generative AI to help us find new arguments and check the proofs. This led to the bound $\chi(G)\leq 2^{4\omega(G)(\log_2\omega(G))^2}$ in Theorem~\ref{main}.

Further work with generative AI suggests that the same method may give a little stronger bound $\log_2\chi(G)\leq(\frac12+o(1))\omega(G)(\log_2\omega(G))^2$ as $\omega(G)\to\infty$, but it needs much more detailed analysis and optimization. We prefer to preserve the bound $2^{4\omega(G)(\log_2\omega(G))^2}$ for the sake of readability. In our forthcoming work, we show that the class of short-holed graphs admits a quasi-polynomial \(\chi\)-bounding function. We take full responsibility for the content of this paper.

\end{document}